\documentclass[11pt,a4paper]{article}
\usepackage[T1]{fontenc}
\usepackage[utf8]{inputenc}
\usepackage{lmodern}
\usepackage[margin=2.2cm]{geometry}
\usepackage{longtable,booktabs,array}
\usepackage{needspace}
\usepackage{multicol}
\usepackage{pdflscape}
\newcolumntype{L}[1]{>{\raggedright\arraybackslash}p{#1}}
\usepackage{microtype}
\PassOptionsToPackage{hyphens}{url}
\usepackage{natbib}
\setcitestyle{authoryear,round,aysep={},yysep={,},notesep={, }}
\usepackage[hidelinks]{hyperref}
\hypersetup{pdftitle={Dating Kerala Inscriptions with Kerala Astronomy: A Parahita Computation},pdfauthor={Thomas Mathew, Byju Mathew, Sivaranjan K. H., Ananthu S.}}
\usepackage{url}
\providecommand{\tightlist}{\setlength{\itemsep}{0pt}\setlength{\parskip}{0pt}}
\renewcommand{\arraystretch}{1.15}
\newcommand{\weburl}[1]{\href{https://#1}{\mbox{https://}\nolinkurl{#1}}}
\newcommand{\doiurl}[1]{\href{https://doi.org/#1}{\mbox{https://doi.org/}\nolinkurl{#1}}}
\newcommand{\tmark}[1]{\hyperlink{note-#1}{\textsuperscript{#1}}}
\newcommand{\occ}{\par\noindent\ignorespaces}
\newcommand{\occhead}{\par\vskip 1.5pt\noindent{\itshape Nearest the published dates:}}
\newcommand{\rem}[1]{\mbox{\scriptsize #1}}
\newcommand{\tnote}[1]{\hypertarget{note-#1}{\textsuperscript{#1}}}

\title{Dating Kerala Inscriptions with Kerala Astronomy:\\ A Parahita Computation}
\author{Thomas Mathew\textsuperscript{1,*}, Byju Mathew\textsuperscript{2}, Sivaranjan K.\ H.\textsuperscript{1}, Ananthu S.\textsuperscript{1}\\[4pt]
\small \textsuperscript{1}PG \& Research Department of Physics, St.\ Stephen's College, Uzhavoor, Kottayam, Keralam, India\\
\small \textsuperscript{2}Department of Malayalam, B.\ C.\ M. College Kottayam (Autonomous), Keralam, India\\
\small \textsuperscript{*}Corresponding author: Thomas Mathew, \href{mailto:mathew.physics@gmail.com}{mathew.physics@gmail.com}\\ \small ORCID: \weburl{orcid.org/0000-0002-5289-4056}}
\date{30 December 2026}

\begin{document}
\maketitle
\begin{abstract}
    Many historical records from Kerala mention dates in astronomical terms: the solar month and day, the weekday, the nak\d{s}atra, the tithi or the sign of Jupiter, often with an era year. The published dates sometimes differ by decades or even centuries. We use Parahita, a traditional system of Kerala astronomy, with our two open tools, the Python library jyotirganita and the Kerala Historical Ephemeris, to date records from their era and astronomical details. We study 128 entries from two compilations, \emph{Kerala Charithrathinte Adisthana Rekhakal} and \emph{South Indian Inscriptions}, vol.~XLIII. Some records are dated to a single day, and some have several possible dates or dates that depend on the reading. Most of the remaining records state no usable year, and their details fit many dates, so astronomy alone cannot determine a single date. We also examined four published dates for the first day of the Kollam era and find that they can be attributed to differences in two conventions. The year is 824 or 825 CE, depending on whether the era's first year is counted as 0 or 1, and the day is 25 July or 25 August, depending on whether the year began with Chingam or Kanni. To our knowledge, this is the first systematic study of these records using the Parahita method. This work introduces an open and reproducible way to date such records using astronomy, alongside textual and historical evidence.
\end{abstract}


\hypertarget{introduction}{\section{Introduction}\label{introduction}}

Many historical records of the Kerala region date themselves in astronomical terms. In this work, we study the inscriptions, copper plates and a few other documents collected in two compilations, \emph{Kerala Charithrathinte Adisthana Rekhakal} (KCAR; \citealp{puthusseri2023}) and \emph{South Indian Inscriptions}, vol.~XLIII (SII XLIII; \citealp{sii43}).
A record may give the solar month and the day of the month, the weekday, the nak\d{s}atra (the lunar mansion in which the Moon stands), the tithi (the lunar day) and the zodiacal sign in which Jupiter stands, often together with a year of an era. The weekday and the era year are just counts but the other elements depend on the positions of the Sun, the Moon and Jupiter. The days on which a record's elements hold can therefore be calculated from the record's own statement.

These records are among the principal sources for the chronology of the C\={e}ra kings of Mahodayapuram and of the later rulers of southern Kerala. The dates assigned to them by Narayanan~(\citeyear{narayanan_perumals}), Veluthat~(\citeyear{veluthat}), Devadevan~(\citeyear{devadevan2020}) and Aneesh~(\citeyear{aneesh2018}, \citeyear{aneesh2025}) differ, sometimes even by decades. Some proposed dates have been tested against the records' own elements, and recently Aneesh~(\citeyear{aneesh2025}) revised Narayanan's date for the Kinalur record (KCAR 128) to one that fits its sky elements. This work examines each record's astronomical statement alone and fits no regnal year to any king. The results can help in reconstructing the reigns of the C\={e}ra kings and the later rulers.

According to K.~V. Sarma, the astronomical works of Kerala state that the Parahita system was introduced in 683 CE. The system is described in Haridatta's \emph{Grahac\={a}ranibandhana} and its \emph{Sa\.{n}graha}, which Sarma edited \citep{haridatta}. The Parahita method was widely used in Kerala and was still prescribed for muh\={u}rtas (auspicious times) even after Parame\'{s}vara introduced the D\d{r}k system, the D\d{r}gga\d{n}ita, in the fifteenth century \citep{haridatta}. We use Parahita as a historically motivated common framework, so that every record is computed in the same way, including candidate days before its introduction and records later than the D\d{r}gga\d{n}ita. The scribes\textquoteright{} months, tithis and Jupiter years may well have come from Parahita almanacs, but the records do not show it: two other traditional systems, the \={A}ryabha\d{t}\={\i}ya and the S\={u}rya-siddh\={a}nta, seldom give a different day (Section 3.2).

We developed two open tools for carrying out the calculations: jyotirganita 1.0.0, an open-source Python library for traditional and modern Indian calendrical astronomy \citep{mathew2026jg}, and the Kerala Historical Ephemeris (\citealp{mathew2026khe}; \weburl{thomas-mathew-lab.github.io/kerala-historical-ephemeris/}), a website with the daily output of jyotirganita for Kerala from 500 to 2025 CE.

To our knowledge, no earlier study has examined these records systematically with Parahita. This work asks which days each record's elements, as read, allow, and how those days relate to the published dates. We also examine four published dates for the first day of the Kollam era and find that they can be attributed to differences in two conventions, namely whether the era's first year is counted as 0 or 1 and whether the year begins with Chingam or Kanni.

\hypertarget{methods}{\section{Methods}\label{methods}}

\textbf{Parahita.} Parahita is a traditional method for computing the positions of the Sun, the Moon and the planets, and the calendar from them. It keeps \={A}ryabha\d{t}a's model and adds a small correction to the \emph{mean places}, the places that the bodies would have if they moved at a steady speed. The correction grows with the years completed since \'{S}aka 444 (522 CE). Its rate differs for the Moon and for each planet, and the Sun has none. It is given in the \emph{Sa\.{n}graha} (vv.~17--18), not in the \emph{Grahac\={a}ranibandhana} itself \citep{haridatta}. Throughout this paper, Parahita means the method as implemented in jyotirganita 1.0.0 \citep{mathew2026jg}, with the conventions given in this section. For days before 522 CE, the library counts the years as negative; this is its own convention and affects only days from 500 to 522 CE.

\subsection{Records and readings}\label{records-and-readings}

\textbf{Which records.} KCAR numbers its records from 1 to 209, and SII XLIII from 1 to 182; many are in both. We include every record that states an era year, a Kali count, the sign of a planet, or a solar month with a nak\d{s}atra. We leave out records that fall outside these criteria: those that state only a regnal year, a month, a month and a tithi, a year of an unnamed count, or the year of a birth. One record in KCAR's appendix, dated in the Christian era, is also left out. Days that a record fixes for future rites are not its date.

\textbf{What a record states.} A Kerala record may name its day by the solar month and by the day of that month, counted from the Sun's entry into a zodiacal sign (sa\.{n}kr\={a}nti). It may add the weekday, the nak\d{s}atra of the Moon, the tithi, the yoga or the kara\d{n}a, the sign of Jupiter (or, rarely, of Saturn), the sixty-year cycle, an era year (Kollam, also called the Malayalam Era, ME; Kali; or \'{S}aka), or a count of days from the start of the Kali age (the Kali aharga\d{n}a). We call these the elements of the record (Table~1); Table~2 gives the solar months and their signs, and the 27 nak\d{s}atras. A \emph{record} is what a compilation prints under one number, usually one inscription or document. An \emph{entry} is one serial number (Sl.) in our tables of results (Table~3 is the summary, Tables 4--9 list the entries). A record in both books is normally one entry, with its number in each; 85 of the 128 entries have both numbers. SII 2, which KCAR prints twice (KCAR 49 and 195), is kept as two entries. KCAR~119, 148 and 157 each have more than one inscription under one number, and each is one entry; in KCAR~119, only the first inscription is dated. KCAR 153a and 153b are separate records (SII 146 and 147). Each date clause in a record is called a \emph{statement}, and a record may have several.

\textbf{Names.} Names follow KCAR's titles in English, with the place spelt as in SII XLIII where it has the record. A record found only in SII is named by its place, as SII gives it, and by what it is written on.

\needspace{14\baselineskip}
\textbf{Table 1.} The elements of a Kerala date.

{\scriptsize\setlength{\tabcolsep}{3pt}\begin{longtable}[]{@{}L{0.17\columnwidth}L{0.33\columnwidth}L{0.24\columnwidth}L{0.22\columnwidth}@{}}
\toprule Element & What it is & How often it recurs & How it is calculated here\\\midrule\endhead
\bottomrule\endlastfoot
Solar month and day & the month named by the Sun's sign, and the day counted from the Sun's entry into it (sa\.{n}kr\={a}nti) & every year & under two month rules (Section 2.2)\\
\midrule[0.3pt]
Weekday & the day of the week & every 7 days & the civil day, sunrise to sunrise\\
\midrule[0.3pt]
Nak\d{s}atra & the lunar mansion, one of 27 equal parts of the zodiac, in which the Moon stands & about every 27 days & current at any moment of the civil day\\
\midrule[0.3pt]
Tithi & the lunar day, one-thirtieth of the Moon's cycle of phases & about every 30 days & current at any moment of the civil day\\
\midrule[0.3pt]
Yoga; kara\d{n}a & a yoga is one of 27 parts of the sum of the Sun's and the Moon's longitudes; a kara\d{n}a is half a tithi & a yoga about every 25 days; the movable kara\d{n}as about every 3\textonehalf{} days & current at any moment of the civil day; computed by the library\\
\midrule[0.3pt]
Sign of Jupiter (rarely Saturn) & the zodiacal sign in which the planet stands & Jupiter about a year in each sign, the same sign about every 12 years; Saturn about every 30 years & at sunrise; Jupiter both mean and true\\
\midrule[0.3pt]
Sixty-year cycle (sa\d{m}vatsara) & a named year of a cycle of sixty & every 60 years & worked out separately for the one record that states it (SII 28)\\
\midrule[0.3pt]
Rising sign (lagna) & the sign rising in the east & every day, each for about two hours & shown, not tested\\
\midrule[0.3pt]
Era year & a year of the Kollam, Kali or \'{S}aka era & once & Kollam as current (both senses where the reading leaves it open); Kali and \'{S}aka in both senses (Section 2.2)\\
\midrule[0.3pt]
Kali day & a count of days from the start of the Kali age & once & in both senses (Section 2.2)\\
\end{longtable}}

\textbf{Tithis.} The tithis are numbered 1 to 15 in each half of the lunar month: in the bright half, the Moon grows from new to full, and in the dark half, it wanes. Pournami (Paur\d{n}am\={a}s\={\i}) is the tithi of the full moon and Amavasi (Am\={a}v\={a}sy\={a}) that of the new moon.

\textbf{Readings.} The date elements are those of each record\textquoteright{}s printed text in KCAR or SII XLIII. Where the two books differ, or a text and its heading or rendering differ, both readings are shown (for example, KCAR 104, 144 and 209). No regnal year is fitted to an accession date; where KCAR gives only a reign, we examine the record's astronomical details alone. Where we test more than one year for a record, we give the date for each year that fits (for example, KCAR 117 in Table 7).

\needspace{26\baselineskip}
\textbf{Table 2.} (a) The solar months and their signs. The same Malayalam name serves for the month and for the sign in which the Sun then stands. (b) The 27 nak\d{s}atras (stars), in order.

\nopagebreak
{\centering\scriptsize\setlength{\tabcolsep}{3pt}\begin{tabular}{@{}lL{0.14\columnwidth}L{0.22\columnwidth}@{\hspace{14pt}}lL{0.14\columnwidth}L{0.22\columnwidth}@{}}
\multicolumn{6}{@{}l}{(a) The solar months and their signs}\\\toprule No. & Month & Sign (Sanskrit, English) & No. & Month & Sign (Sanskrit, English)\\\midrule
1 & Chingam & Si\d{m}ha, Leo & 7 & Kumbham & Kumbha, Aquarius\\
2 & Kanni & Kany\={a}, Virgo & 8 & Meenam & M\={\i}na, Pisces\\
3 & Thulam & Tul\={a}, Libra & 9 & Medam & Me\d{s}a, Aries\\
4 & Vrischikam & V\d{r}\'{s}cika, Scorpio & 10 & Edavam & V\d{r}\d{s}abha, Taurus\\
5 & Dhanu & Dhanus, Sagittarius & 11 & Midhunam & Mithuna, Gemini\\
6 & Makaram & Makara, Capricorn & 12 & Karkidakam & Karka\d{t}a, Cancer\\
\bottomrule
\end{tabular}\par}

\smallskip\needspace{13\baselineskip}
{\centering\scriptsize\setlength{\tabcolsep}{3pt}\renewcommand{\arraystretch}{1.0}\begin{tabular}{@{}lll@{\hspace{10pt}}lll@{\hspace{10pt}}lll@{}}
\multicolumn{9}{@{}l}{(b) The nak\d{s}atras, in order}\\\toprule No. & Malayalam & Sanskrit & No. & Malayalam & Sanskrit & No. & Malayalam & Sanskrit\\\midrule
1 & Aswathi & A\'{s}vin\={\i} & 10 & Makam & Magh\={a} & 19 & Moolam & M\={u}la\\
2 & Bharani & Bhara\d{n}\={\i} & 11 & Pooram & P\={u}rva-phalgun\={\i} & 20 & Pooradam & P\={u}rv\={a}\d{s}\={a}\d{d}h\={a}\\
3 & Karthika & K\d{r}ttik\={a} & 12 & Uthram & Uttara-phalgun\={\i} & 21 & Uthradam & Uttar\={a}\d{s}\={a}\d{d}h\={a}\\
4 & Rohini & Rohi\d{n}\={\i} & 13 & Atham & Hasta & 22 & Thiruvonam & \'{S}rava\d{n}a\\
5 & Makayiram & M\d{r}ga\'{s}\={\i}r\d{s}a & 14 & Chithira & Citr\={a} & 23 & Avittam & Dhani\d{s}\d{t}h\={a}\\
6 & Thiruvathira & \={A}rdr\={a} & 15 & Chothi & Sv\={a}t\={\i} & 24 & Chathayam & \'{S}atabhi\d{s}aj\\
7 & Punartham & Punarvasu & 16 & Vishakham & Vi\'{s}\={a}kh\={a} & 25 & Pooruruttathi & P\={u}rva-bh\={a}drapad\={a}\\
8 & Pooyam & Pu\d{s}ya & 17 & Anizham & Anur\={a}dh\={a} & 26 & Uthrattathi & Uttara-bh\={a}drapad\={a}\\
9 & Ayilyam & \={A}\'{s}le\d{s}\={a} & 18 & Thrikketta & Jye\d{s}\d{t}h\={a} & 27 & Revathi & Revat\={\i}\\
\bottomrule
\end{tabular}\par}\medskip

\subsection{Calculation}\label{calculation}

\textbf{A worked example (KCAR 93).} The first Puravasseri temple inscription (KCAR 93; Table~4, Sl.~7) states Kollam 336, Edavam 5/6 (the day number may count the days completed, \emph{elapsed}, or the day that is running, \emph{current}), a Saturday and the nak\d{s}atra Makayiram. (1) The era year limits the search to Kollam 336, from 28 July 1160 to 27 July 1161 CE. (2) Edavam of that year began on 24 April 1161 CE under the default rule and on 25 April under the following-day rule (both are explained below), so its day 5 or 6 is 28, 29 or 30 April 1161 CE. (3) Of these three days, only 29 April is a Saturday, and on that day, Makayiram is current; it is Edavam 6 under the first rule and Edavam 5 under the second. (4) That one day is the computed date, the day that Mahalingam~(\citeyear{mahalingam}) also printed. A reader can find it in the Kerala Historical Ephemeris, on the Parahita line of 29 April 1161 CE at Thrissur.

\textbf{When a day matches.} A day is a \emph{match} when every tested element holds on it. The \emph{civil day} runs from one sunrise to the next. Each element must hold at some moment of that day. The elements need not all hold at the same moment, because the record does not say at which moment they hold. The rule is permissive: a day can be accepted although its elements never hold together. An asterisk in the tables marks a tithi or nak\d{s}atra that begins after sunrise, so that a reader who prefers a sunrise rule can apply it. If the tithi and the nak\d{s}atra had to be current at sunrise, 17 of the 19 entries dated to a day would still keep one.

The sign of a planet is taken at sunrise. Jupiter and Saturn move so little in a day that this differs from a whole-day rule only on a day when the planet enters a new sign. Jupiter is tested both by its mean place, which moves at a steady speed, and by its true place, which can run ahead or behind by some degrees and occasionally moves backwards. The two can stand in different signs for some weeks or months. A rising sign (lagna), which six records state, is shown but not tested.

\enlargethispage{\baselineskip}\textbf{Month rules.} The Sun may enter a sign at any hour, so a rule must decide which civil day is the first of the solar month. We use two rules. The \emph{default rule} is the apar\={a}h\d{n}a rule that Sewell and Dikshit give for Kerala \citep{sewelldikshit1896}. It divides the daytime into five equal parts. If the Sun enters the sign within the first three parts, the day of the sa\.{n}kr\={a}nti is the first of the month; otherwise the next day is. The \emph{following-day rule} begins the month on the day after the sa\.{n}kr\={a}nti, whatever its hour. We use it to show how far the dates depend on the choice of the month's first day. The two rules differ only when the Sun enters a sign early in the day; both results are then shown, except in the month counts of Table~8, which use the default rule.

A third rule, the \emph{sunset rule}, is the one that Sewell and Dikshit give for the Tamil country \citep{sewelldikshit1896}: the month begins on the day of the sa\.{n}kr\={a}nti if the Sun enters the sign before sunset, and on the next day otherwise. We did not search the records with it. It is noted only where a published day falls under it (KCAR 35, 67 and 102).

\textbf{Years and counts.} A Kollam year may begin in Chingam or in Kanni (Section 4.3); both are tested. A year is \emph{current} when its number names the year that is running. It is \emph{elapsed} when its number counts the years completed, so that 336 elapsed is 337 current. We take a Kollam year as the current year, and a day of the month as the day written. Where the reading leaves the sense open, or marks the number as elapsed, we search both senses and write the numbers searched with a slash (Kollam 392/393, Meenam 18/19).

Five records give their Kollam year as the \emph{etir \={a}\d{n}\d{t}u} of another year. We take this as the next year. KCAR 92, for example, gives the \emph{etir \={a}\d{n}\d{t}u} of 325, which we take as 326. To test this, we searched three years for each of four records. For KCAR 92, these are 325, 326 and 327. In three of the four records tested (KCAR 92, 106 and 111), the elements hold only in the next year. For the fourth (KCAR 95), they hold only in the same year, 336, not in the next (Table 7). The fifth, KCAR 89, states only a month, so its year cannot be tested.

A Kali count is tested in both senses, a Kali year as years elapsed and as the current year, and a Kali day as days elapsed and with the Kali epoch as day 1; where the two senses give different days, each is labelled. A \'{S}aka year is accepted as elapsed or current.

\textbf{Place and calendar.} Every record was computed for Thrissur, a central place. Kozhikode and Thiruvananthapuram give the same single days; only the ends of some ranges and some day counts change slightly. Years are CE unless an era is named. Computed dates are Julian, with the Gregorian date (G) added from 15 October 1582 CE. Published dates keep the source's values and its uncertainty (``c.'', ``may be'', ``?''), and text in quotation marks is as printed; where a source does not state the calendar, we compare its date as Julian. A range is given with the year from Chingam unless labelled, and runs from the first to the last day allowed by mean or true Jupiter; the ephemeris gives both places for each day. Solar months, nak\d{s}atras and tithis have Malayalam spellings; other Sanskrit terms are in IAST.

\textbf{Search.} For each record, we searched for the days on which all its tested elements hold. If the record states a usable era year or Kali count, we searched the corresponding years or days. For the other records, we searched the whole period of the Kerala Historical Ephemeris, 500--2025 CE. Each day was found in the daily tables of the ephemeris and then computed again with the library's own search; both use jyotirganita, so the second checks the first and is not an independent computation. The same search was run for the 23 entries compared in Section 3.2 with the \={A}ryabha\d{t}\={\i}ya and S\={u}rya-siddh\={a}nta methods of the library.

Four things are not in the ephemeris: yogas and kara\d{n}as, which the library computes, the lunar months that SII 28 and KCAR 77 state, and the sixty-year cycle of SII 28 (note~8 to Table 4).

\needspace{6\baselineskip}

\subsection{How the results are classified}\label{classification-of-the-outcomes}

For each entry, we look for the days on which all the tested elements hold. The results fall into six groups, each with its own table:\vspace{-0.5\baselineskip}
\begin{itemize}\tightlist
\item \textbf{A single result} (Table 4): one day or neighbouring days, a month, or part or all of a year.
\item \textbf{Several results} (Table 5): two to four possible dates.
\item \textbf{An era conversion} (Table 6): the record states only an era year or a Kali day.
\item \textbf{A date that depends on a reading} (Table 7): the date changes with how the text is read, the text is not yet decoded, or one or more elements do not fit and have to be set aside.
\item \textbf{Recurring elements} (Table 8): no usable era year or Kali count is stated, and the elements hold on many occasions. We show those nearest the published dates, but every other occasion is equally allowed.
\item \textbf{No match} (Table 9): no day in the stated year or years fits the record as KCAR or SII XLIII reads it, and we set no element aside.
\end{itemize}\vspace{-0.7\baselineskip}

Neighbouring days that differ only by a convention, such as the month rule, count as one result. A record with several date statements is placed by its most exact one, or, of two equally exact, by the one that has a match.

The results are not equally strong. A conversion only turns the stated year, month or day into a modern date. A tested result also satisfies a further element, such as the weekday, the nak\d{s}atra or Jupiter's sign.

\subsection{Published dates}\label{published-dates-and-new-dates}

\textbf{How earlier authors obtained their dates.} Kielhorn used the \={A}rya-siddh\={a}nta for the solar months, with a rule for the first day taken from Trivandrum and Calicut calendars, and Jupiter's mean sign, later testing the true place as well \citep{kielhorn1896}. Schram used the tables of Warren, Jacobi and Kielhorn, and tested current and elapsed years \citep{schram1896}. Swamikannu Pillai's \emph{Indian Ephemeris} rests mainly on the S\={u}rya-siddh\={a}nta, takes the solar months from the first \={A}rya-siddh\={a}nta and adjusts modern mean motions for the planets \citep{swamikannu1922}; the editors of the \emph{Travancore Archaeological Series} (TAS) credit many of their date calculations and checks to him or to his \emph{Ephemeris}, and some to Kielhorn, Fleet or Sewell \citep{tas1,tas2,tas3,tas4,tas5}. Devadevan gives his own list of reign periods, which changed between his two works, and some of his years differ between them \citep{devadevan2014,devadevan2020}. Sewell compiled his dates from TAS and other publications \citep{sewell1932}; where he repeats an earlier date, we do not treat it as independent evidence. None of these sources states that a date was computed with Parahita.

A Kollam year runs over parts of two CE years, and many authors convert it by adding 824 or 825 whatever the month. A published year that differs from ours by one is therefore usually such a conversion, not another reading, and is not discussed further. One example is KCAR 151, where Kollam 653 is given as 1477 and as 1478 CE.

\textbf{How they were collected.} The published dates were collected from the citations in Ramachandran (KCAR), the SII XLIII headings and literature searches. A date that only restates the era year, month or day in the record is not shown, nor is a date that its author later withdrew (Gopinatha Rao for KCAR 75). Other days that an author only lists as also fitting are left out (Daniel and Kielhorn for KCAR 133). The published dates were compiled by AI models and checked against the cited sources. Elamkulam's writings are cited from his selected works, published in 2005.

\hypertarget{results}{\section{Results}\label{results}}

\hypertarget{the-dated-records}{\subsection{Results with the Parahita method}\label{the-dated-records}}

\enlargethispage{2\baselineskip}Tables 4--9 compare the computed results with published dates for 128 entries. Table 3 gives a summary. Sections 4.1 and 4.2 discuss the records that most need comment, and the Appendix is an index of the records by their KCAR and SII numbers.

\nopagebreak\textbf{Table 3.} Summary of the computed results.

{\scriptsize\setlength{\LTpre}{2pt}\setlength{\tabcolsep}{3pt}\begin{longtable}[]{@{}L{0.12\columnwidth}L{0.70\columnwidth}L{0.12\columnwidth}@{}}
\toprule Table No. & Result & No. of entries\\\midrule\endhead
\bottomrule\endlastfoot
4 & A single result: one day or neighbouring days, a month, or part or all of a year & 28\\
5 & Several results & 6\\
6 & An era conversion & 8\\
7 & A date that depends on a reading (one undecoded) & 17\\
8 & Recurring elements, no usable era year stated & 65\\
9 & No match & 4\\
\end{longtable}}

\newgeometry{margin=1.5cm}
\begin{landscape}\hypersetup{pdfview=Fit}\footnotesize\setlength{\tabcolsep}{5pt}\renewcommand{\arraystretch}{1.0}
\noindent{\scriptsize\renewcommand{\arraystretch}{1.1}\renewcommand{\arraystretch}{1.3}\makebox[\linewidth][c]{\begin{tabular*}{\dimexpr0.92\linewidth+50pt\relax}[t]{@{}l@{\hspace{28pt}}l@{\extracolsep{\fill}}l@{\extracolsep{0pt}\hspace{28pt}}l@{}}
\multicolumn{4}{@{}l}{\footnotesize\textbf{How to read the tables}}\\[3pt]
\toprule In the table & Meaning & In the table & Meaning\\\midrule
\textbf{Bold computed date} & All the tested elements hold, as the record is read & * & The tithi or nak\d{s}atra begins after sunrise on that day\\
Plain computed date & Depends on a reading or on the sunset rule, or is one of many possible dates & G & Gregorian date; other computed dates are Julian\\
17/18 Apr & Neighbouring days, counted as one result & A, in B; also A's & A's date, as reported by B\\
Kollam 392/393 & Each number was tested & section list & A date from KCAR's list of its sections\\\bottomrule
\end{tabular*}}\par}\medskip

\Needspace{22\baselineskip}
\subsubsection{A single result}\label{single-result}
{\small Of the 28 entries, 19 are dated to one day or neighbouring days, 6 to a month, 2 to a part of a year and 1 to a whole year. Seven of the 28 entries (Sl.~5, 8, 23 and 25--28) are calendar conversions, which nothing in the record tests; the other 21 are tested by at least one further element. For 12 of the 19 day results (Sl.~1, 2, 7--10, 13--16, 20 and 21), our computed day, or one of our neighbouring days, agrees with a day already published by an earlier author. For the other seven (Sl.~11, 19, 22--24, 26 and 27), the sources we consulted give only years. Further elements test four of these seven, and Sl.~23, 26 and 27 are calendar conversions.\par}\medskip
\hypertarget{table-4}{}
\begin{longtable}{@{}L{0.025\linewidth}L{0.165\linewidth}L{0.19\linewidth}L{0.05\linewidth}L{0.215\linewidth}L{0.275\linewidth}@{}}
\multicolumn{6}{@{}l}{\textbf{Table 4. Records with a single result} (28 entries)}\\*[3pt]
\toprule Sl. & Record & Elements as read & Type & Computed result & Published dates\\*\midrule
\endfirsthead
\multicolumn{6}{@{}l}{\textbf{Table 4. Records with a single result} (28 entries) (continued)}\\*[3pt]
\toprule Sl. & Record & Elements as read & Type & Computed result & Published dates\\*\midrule
\endhead
\multicolumn{6}{@{}r}{\scriptsize continued}\\\endfoot
\bottomrule\endlastfoot
1\hypertarget{record-1}{} & \textbf{Kollur Madam copper plates}\newline{\scriptsize KCAR 79 \textperiodcentered{} SII 152} & Kollam 364; Dhanu 1/2; Saturday; Chathayam & Day & \textbf{26 Nov 1188} & 26 Nov 1188 ({\scriptsize Swamikannu Pillai, in Subrahmanya Aiyar~\citeyear{tas4}; Sewell~\citeyear{sewell1932}})\newline 1188 ({\scriptsize Ramachandran~\citeyear{puthusseri2023}})\newline 1189 ({\scriptsize Narayanan~\citeyear{narayanan_perumals}; Raghava Varier~\citeyear{sii43}})\\
\midrule[0.4pt]
2\hypertarget{record-2}{} & \textbf{Mampalli copper plate~1}\newline{\scriptsize KCAR 80 \textperiodcentered{} SII 135} & Kollam 149; Vrischikam; Sunday; Aswathi; Jupiter in Thulam & Day & \textbf{9 Nov 973}*\,\tmark{1} & 9 Nov 973 ({\scriptsize Rangacharya~\citeyear{rangacharya1919c}})\newline 10 Nov 973 ({\scriptsize TAS V, ed. Ramanatha Ayyar~\citeyear{tas5}; Sankar~\citeyear{sankar1927}})\newline 9 Nov 974 ({\scriptsize TAS IV, ed. Subrahmanya Aiyar~\citeyear{tas4}; Sewell~\citeyear{sewell1932}})\newline 973; also Kielhorn's 9 Nov 973 ({\scriptsize Narayanan~\citeyear{narayanan_perumals}})\newline 973 ({\scriptsize Ramachandran~\citeyear{puthusseri2023}; Veluthat~\citeyear{veluthat}})\newline 974 ({\scriptsize Raghava Varier~\citeyear{sii43}; Elamkulam~\citeyear{elamkulam}; Sreedhara Menon~\citeyear{sreedharamenon2010}})\newline Kollam 149 = 974 ({\scriptsize Velu Pillai~\citeyear{velupillai1940}})\newline 973--974 ({\scriptsize Devadevan~\citeyear{devadevan2020}})\\
\midrule[0.4pt]
3\hypertarget{record-3}{} & \textbf{Ettisayum (song)}\newline{\scriptsize KCAR 87} & Kollam 296; Jupiter in Kumbham & Part of year & \textbf{27/28 Jul 1120 -- 18 Jan 1121} & Kollam 296 Chingam 11 ({\scriptsize Elamkulam~\citeyear{elamkulam}})\newline 1120 ({\scriptsize Ramachandran~\citeyear{puthusseri2023}})\\
\midrule[0.4pt]
4\hypertarget{record-4}{} & \textbf{Azhakiyapandiyapuram inscription}\newline{\scriptsize KCAR 88} & Kollam 299; Jupiter in Midhunam & Whole year & \textbf{28 Jul 1123 -- 26/27 Jul 1124} & 1124 ({\scriptsize Ramachandran~\citeyear{puthusseri2023}; Subrahmanya Aiyar~\citeyear{tas3}})\newline c. 1124 ({\scriptsize Mahalingam~\citeyear{mahalingam}})\\
\midrule[0.4pt]
5\hypertarget{record-6}{} & \textbf{Suchindram inscription~1}\newline{\scriptsize KCAR 90} & Kollam 320; Meenam & Month & \textbf{22 Feb -- 23/24 Mar 1145} & 1145 ({\scriptsize Ramachandran~\citeyear{puthusseri2023}; Subrahmanya Aiyar~\citeyear{tas4}; Sewell~\citeyear{sewell1932}})\newline c. 1145 ({\scriptsize Mahalingam~\citeyear{mahalingam}})\\
\midrule[0.4pt]
6\hypertarget{record-7}{} & \textbf{Suchindram inscription~3}\newline{\scriptsize KCAR 92} & Kollam 325/326/327; Vrischikam; Jupiter in Kanni\tmark{2} & Month & \textbf{28 Oct -- 25 Nov 1150} & 1150 ({\scriptsize Ramachandran~\citeyear{puthusseri2023}; Sewell~\citeyear{sewell1932}})\newline c. 1151 ({\scriptsize Mahalingam~\citeyear{mahalingam}})\\
\midrule[0.4pt]
7\hypertarget{record-8}{} & \textbf{Puravasseri temple inscription~1}\newline{\scriptsize KCAR 93 \textperiodcentered{} SII 174} & Kollam 336; Edavam 5/6; Saturday; Makayiram & Day & \textbf{29 Apr 1161} & 29 Apr 1161 ({\scriptsize Mahalingam~\citeyear{mahalingam}})\newline 1161 ({\scriptsize Ramachandran~\citeyear{puthusseri2023}; Raghava Varier~\citeyear{sii43}})\\
\midrule[0.4pt]
8\hypertarget{record-10}{} & \textbf{Puravasseri temple inscription~4}\newline{\scriptsize KCAR 100 \textperiodcentered{} SII 177} & Kollam 372; Vrischikam 21/22 & Day & \textbf{16/17/18 Nov 1196}\,\tmark{3} & 17 Nov 1196 ({\scriptsize Mahalingam~\citeyear{mahalingam}})\newline 1196 ({\scriptsize Ramachandran~\citeyear{puthusseri2023}})\newline 1197 ({\scriptsize Raghava Varier~\citeyear{sii43}})\\
\midrule[0.4pt]
9\hypertarget{record-11}{} & \textbf{Vellayani inscription}\newline{\scriptsize KCAR 102 \textperiodcentered{} SII 163} & Kollam 371/372; Medam 24/25; Jupiter in Karkidakam & Day & \textbf{17/18 Apr 1196}\newline {\scriptsize sunset rule:} 16/17 Apr 1196 & 17 Apr 1196 ({\scriptsize Schram~\citeyear{schram1896}})\newline 16 or 17 Apr 1196 ({\scriptsize Swamikannu Pillai, in Subrahmanya Aiyar~\citeyear{tas3}})\newline 1196 ({\scriptsize Ramachandran~\citeyear{puthusseri2023}; Raghava Varier~\citeyear{sii43}})\\
\midrule[0.4pt]
10\hypertarget{record-12}{} & \textbf{Kathinamkulam inscription}\newline{\scriptsize KCAR 106 \textperiodcentered{} SII 160} & Kollam 389/390/391; Meenam 18/19; Thursday; Dashami (tithi 10, half not stated); Pooyam; Jupiter in Kumbham; Medam rising (lagna, not computed)\tmark{2} & Day & \textbf{12 Mar 1215} & 12 Feb 1215 ({\scriptsize Subrahmanya Aiyar~\citeyear{tas4}; Sewell~\citeyear{sewell1932}})\newline 12 Mar 1215 ({\scriptsize Kielhorn~\citeyear{kielhorn1903}; Schram~\citeyear{schram1896}})\newline 1214 ({\scriptsize Sundaram Pillai~\citeyear{sundarampillai1895}; Nagam Aiya~\citeyear{nagamaiya1906}})\newline Kollam 389 = 1215 ({\scriptsize Raghava Varier~\citeyear{sii43}})\newline 1215 ({\scriptsize Ramachandran~\citeyear{puthusseri2023}})\\
\midrule[0.4pt]
11\hypertarget{record-13}{} & \textbf{Thirukandiyur inscription~2}\newline{\scriptsize KCAR 108} & (1) Kollam 392/393; Thulam 17/18; Friday; Anizham; Jupiter in Medam\newline (2) Kollam 393/394; Medam 8/9; Sunday; Makayiram; Jupiter in Edavam & Day & (1) \textbf{14 Oct 1216}*\newline (2) \textbf{1 Apr 1218} (default rule only)\,\tmark{4} & 1218 ({\scriptsize Ramachandran~\citeyear{puthusseri2023}; Daniel~\citeyear{daniel1924}})\\
\midrule[0.4pt]
12\hypertarget{record-14}{} & \textbf{Thiruvallam temple inscription~1}\newline{\scriptsize KCAR 109} & Kollam 399/400; Makaram; Jupiter in Vrischikam & Month & \textbf{26/27 Dec 1223 -- 24 Jan 1224} & c. end of Jan 1144, Kollam 319\,\tmark{5} ({\scriptsize Sundaram Pillai~\citeyear{sundarampillai1895}})\newline Kollam 319 = 1144 ({\scriptsize Rangacharya~\citeyear{rangacharya1919c}})\newline 1144 ({\scriptsize Sewell~\citeyear{sewell1932}})\newline Kollam 319 ({\scriptsize Velu Pillai~\citeyear{velupillai1940}})\newline 1224 ({\scriptsize Ramachandran~\citeyear{puthusseri2023}; Subrahmanya Aiyar~\citeyear{tas3}})\\
\midrule[0.4pt]
13\hypertarget{record-15}{} & \textbf{Thiruvallam temple inscription~2}\newline{\scriptsize KCAR 110} & Kollam 411/412; Makaram 5/6; Sunday; Pooram; Jupiter in Vrischikam & Day & \textbf{30 Dec 1235} (default rule only) & 30 Dec 1235 ({\scriptsize Swamikannu Pillai, in Subrahmanya Aiyar~\citeyear{tas3}})\newline 1236 ({\scriptsize Ramachandran~\citeyear{puthusseri2023}})\\
\midrule[0.4pt]
14\hypertarget{record-16}{} & \textbf{Manalikkara inscription}\newline{\scriptsize KCAR 111} & Kollam 410/411/412; Medam 27/28; Jupiter in Vrischikam\tmark{2} & Day & \textbf{20/21 Apr 1236} & 21 Apr 1236 ({\scriptsize Mahalingam~\citeyear{mahalingam}; Swamikannu Pillai, in Subrahmanya Aiyar~\citeyear{tas3}})\newline 10 May 1236 ({\scriptsize Schram~\citeyear{schram1896}})\newline c. Apr 1235 ({\scriptsize Sundaram Pillai~\citeyear{sundarampillai1895}})\newline 1236 ({\scriptsize Ramachandran~\citeyear{puthusseri2023}})\\
\midrule[0.4pt]
15\hypertarget{record-17}{} & \textbf{Thiruvallam temple inscription~3}\newline{\scriptsize KCAR 112} & Kollam 412/413; Makaram 10/11; Sunday; Revathi; Jupiter in Dhanu & Day & \textbf{4 Jan 1237} & 4 Jan 1237 ({\scriptsize Swamikannu Pillai, in Subrahmanya Aiyar~\citeyear{tas3}; Kielhorn~\citeyear{kielhorn1896}})\newline 1237 ({\scriptsize Ramachandran~\citeyear{puthusseri2023}})\\
\midrule[0.4pt]
16\hypertarget{record-18}{} & \textbf{Varkala temple inscription}\newline{\scriptsize KCAR 113} & Kollam 427/428; Edavam 21/22; Wednesday; Panchami (tithi 5, bright half); Jupiter in Medam; Karkidakam rising (lagna, not computed) & Day & \textbf{15 May 1252} & 15 May 1252 ({\scriptsize Kielhorn~\citeyear{kielhorn1903}; Schram~\citeyear{schram1896}})\newline 1252 ({\scriptsize Ramachandran~\citeyear{puthusseri2023}; Subrahmanya Aiyar~\citeyear{tas4}})\\
\midrule[0.4pt]
17\hypertarget{record-19}{} & \textbf{Chathannur temple inscription}\newline{\scriptsize KCAR 115 \textperiodcentered{} SII 156} & (1) Kollam 446(?); Medam; Jupiter in Vrischikam\newline (2) ``year 8''; Medam; Jupiter in Makaram & Month & (1) \textbf{26 Mar -- 25 Apr 1271}\newline (2) {\scriptsize 154 months between 500 and 2025~CE, one of them in 1273}\rlap{\,\tmark{6}} & 1273 ({\scriptsize Ramachandran~\citeyear{puthusseri2023}; Raghava Varier~\citeyear{sii43}})\\
\midrule[0.4pt]
18\hypertarget{record-46}{} & \textbf{(a) Sri Padmanabhaswamy temple: Krishnan Kovil inscription; (b) Vadasseri Krishnan Kovil inscription}\newline{\scriptsize KCAR 119 \textperiodcentered{} (a) SII 162, dated; (b) SII 173, undated} & \'{S}aka 1296; Jupiter in Chingam & Part of year & \textbf{7 Aug 1374 -- 26 Mar 1375} & 1374 ({\scriptsize Ramachandran~\citeyear{puthusseri2023}})\newline 1374--1375 ({\scriptsize Kielhorn, in Gopinatha Rao~\citeyear{tas1}})\newline 1374--1375 ({\scriptsize Sewell~\citeyear{sewell1932}})\newline (a) c. 14th c.; (b) c. 15th c. ({\scriptsize Raghava Varier~\citeyear{sii43}})\\
\midrule[0.4pt]
19\hypertarget{record-20}{} & \textbf{Suchindram temple inscription}\newline{\scriptsize KCAR 146 \textperiodcentered{} SII 181} & Kollam 646/647; Kali 4572; Medam 12; Jupiter in Kanni; Saturn in Edavam & Day & \textbf{8 Apr 1471} & 1471 ({\scriptsize Ramachandran~\citeyear{puthusseri2023}; Raghava Varier~\citeyear{sii43}})\\
\midrule[0.4pt]
20\hypertarget{record-21}{} & \textbf{Suchindram Siva temple inscription}\newline{\scriptsize KCAR 147 \textperiodcentered{} SII 182} & Kollam 654(?); Thulam; Kali day 1,672,731; Monday; Prathipadam (tithi 1, half not stated); Anizham; Jupiter in Edavam; Kanni rising (lagna, not computed) & Day & {\scriptsize Kali epoch as day 1:} \textbf{26 Oct 1478}*\newline {\scriptsize days elapsed:} no day\tmark{7} & 26 Oct 1478 ({\scriptsize Kielhorn~\citeyear{kielhorn1903}})\newline 1216 ({\scriptsize Raghava Varier~\citeyear{sii43}})\newline 1478 ({\scriptsize Ramachandran~\citeyear{puthusseri2023}})\\
\midrule[0.4pt]
21\hypertarget{record-22}{} & \textbf{Keralapuram Siva temple inscriptions}\newline{\scriptsize KCAR 148 \textperiodcentered{} SII 153} & Kollam 782/783; Medam 6; Jupiter in Meenam & Day & \textbf{3 Apr 1607}\newline (G 13 Apr) & 3 Apr 1607 ({\scriptsize Kielhorn~\citeyear{kielhorn1896}})\newline 1607 ({\scriptsize Ramachandran~\citeyear{puthusseri2023}; Raghava Varier~\citeyear{sii43}})\\
\midrule[0.4pt]
22\hypertarget{record-23}{} & \textbf{Navaykkulam inscription}\newline{\scriptsize KCAR 150 \textperiodcentered{} SII 157} & (1) Kollam 613/614; Edavam 20; Monday; Dwitheeya (tithi 2, half not stated); Punartham; Midhunam rising (lagna, not computed)\newline (2) Kollam 614/615; Edavam 21/22; Monday; Panchami (tithi 5, half not stated); Pooyam; Edavam rising (lagna, not computed)\newline (3) Kollam 614/615; Edavam 22/23 & Day & (1) no match\newline (2) \textbf{18 May 1439}\newline (3) {\scriptsize Kollam 614:} \textbf{18/19/20 May 1439}\newline (3) {\scriptsize Kollam 615:} \textbf{18/19 May 1440} & 1439 ({\scriptsize Ramachandran~\citeyear{puthusseri2023}; Raghava Varier~\citeyear{sii43}; Joseph~\citeyear{joseph1924}})\newline 1437; 1439 ({\scriptsize Sewell~\citeyear{sewell1932}})\\
\midrule[0.4pt]
23\hypertarget{record-62}{} & \textbf{Kollam stone inscription}\newline{\scriptsize KCAR 151} & Kollam 653; Edavam 7 & Day & \textbf{3/4 May 1478} & 1477 ({\scriptsize Ramachandran~\citeyear{puthusseri2023}})\newline 1478 ({\scriptsize Subrahmanya Aiyar~\citeyear{tas4}})\\
\midrule[0.4pt]
24\hypertarget{record-26}{} & \textbf{Puttangadi Jaina basadi inscription}\newline{\scriptsize SII 28} & \'{S}aka 1606; Jye\d{s}\d{t}ha (am\={a}nta); Panchami (tithi 5, dark half); Friday; sa\d{m}vatsara Rakt\={a}k\d{s}i\tmark{8} & Day & \textbf{23 May 1684}\newline (G 2 Jun) & 1684 ({\scriptsize Raghava Varier~\citeyear{sii43}})\\
\midrule[0.4pt]
25\hypertarget{record-27}{} & \textbf{Varadur copper plate}\newline{\scriptsize SII 29} & Kollam 889; Kumbham & Month & \textbf{28/29 Jan -- 26/27 Feb 1714}\newline (G 8/9 Feb -- 9/10 Mar) & 1714 ({\scriptsize Raghava Varier~\citeyear{sii43}})\\
\midrule[0.4pt]
26\hypertarget{record-29}{} & \textbf{Pilakkot copper plate}\newline{\scriptsize SII 44} & Kollam 921; Karkidakam 3 & Day & \textbf{4 Jul 1746}\newline (G 15 Jul) & 1746 ({\scriptsize Raghava Varier~\citeyear{sii43}})\\
\midrule[0.4pt]
27\hypertarget{record-30}{} & \textbf{Chelembra copper plate}\newline{\scriptsize SII 50} & Kollam 975; Makaram 25 & Day & \textbf{24/25 Jan 1800}\newline (G 4/5 Feb) & 1800 ({\scriptsize Raghava Varier~\citeyear{sii43}})\\
\midrule[0.4pt]
28\hypertarget{record-31}{} & \textbf{Arthat inscription}\newline{\scriptsize SII 68} & Kollam 981; Makaram & Month & \textbf{31 Dec 1805 -- 28/29 Jan 1806}\newline (G 12 Jan -- 9/10 Feb 1806) & 1806 ({\scriptsize Raghava Varier~\citeyear{sii43}})\\
\end{longtable}
\par\smallskip{\scriptsize\setlength{\parskip}{2.5pt plus .5pt}\textbf{Notes to Table 4}\par\nopagebreak \tnote{1}\,KCAR 80: Aswathi begins only late that night. If Aswathi had to be current at sunrise, no day would fit. \par \tnote{2}\,KCAR 92, 106, 111: the years are written as the \emph{etir \={a}\d{n}\d{t}u} of 325, 389 and 410. The elements hold in Kollam 326, 390 and 411, the years Elamkulam~(\citeyear{elamkulam}) gives. For KCAR 106, Raghava Varier and Sundaram Pillai take 389 itself, and for KCAR 111, Sundaram Pillai takes 410 itself. \par \tnote{3}\,KCAR 100: if Kollam 372 is an elapsed year, the day is 17/18 November 1197 CE, in the year Raghava Varier gives. \par \tnote{4}\,KCAR 108: the two statements name different years and need not share one date; each is dated to one day. \par \tnote{5}\,KCAR 109: the dates Kollam 319 and 1144 rest on Sundaram Pillai's reading of the year; see Section 4.1. \par \tnote{6}\,KCAR 115: both books mark the year 446 as doubtful, but Jupiter is in Vrischikam in Medam of that year, as stated. The record gives two dates, Kollam 446(?), when the work began, and ``year 8'', when it was finished. We did not use ``year 8'' as a Kollam year. KCAR's footnote gives it as the forty-eighth year, that is, Kollam 448 (1273 CE, the year both books give), when Jupiter is in Makaram as stated. \par \tnote{7}\,KCAR 147: KCAR reads a word in the verse, with doubt, as Kollam 654, and its rendering gives the day as the end of Thulam and the tithi as in the bright half; the date does not depend on these. Counted as days elapsed, the Kali day is 27 October 1478 CE, which is not the stated weekday. The SII heading gives 1216 CE, which does not follow from the Kali day. \par \tnote{8}\,SII 28: the lunar month ends at new moon (am\={a}nta) and is named by the Sun's sign at the new moon that begins it. In the southern sixty-year cycle, (\'{S}aka years elapsed + 11) mod 60 + 1, with Prabhava as year 1, gives year 58, Rakt\={a}k\d{s}i, for \'{S}aka 1606.\par}

\Needspace{22\baselineskip}
\subsubsection{Several results}\label{several-results}
{\small In the six entries of Table 5, the elements leave two to four results, and all of them are shown.\par}\medskip
\hypertarget{table-5}{}
\begin{longtable}{@{}L{0.025\linewidth}L{0.165\linewidth}L{0.19\linewidth}L{0.05\linewidth}L{0.215\linewidth}L{0.275\linewidth}@{}}
\multicolumn{6}{@{}l}{\textbf{Table 5. Records with several results} (6 entries)}\\*[3pt]
\toprule Sl. & Record & Elements as read & Type & Computed result & Published dates\\*\midrule
\endfirsthead
\multicolumn{6}{@{}l}{\textbf{Table 5. Records with several results} (6 entries) (continued)}\\*[3pt]
\toprule Sl. & Record & Elements as read & Type & Computed result & Published dates\\*\midrule
\endhead
\multicolumn{6}{@{}r}{\scriptsize continued}\\\endfoot
\bottomrule\endlastfoot
1\hypertarget{record-32}{} & \textbf{Perunna temple inscription~1}\newline{\scriptsize KCAR 32 \textperiodcentered{} SII 132} & Meenam 20/21; Sunday; Punartham; Jupiter in Makaram & Day & \textbf{8 Mar 526}\newline \textbf{12 Mar 1060}*\newline \textbf{17 Mar 1510}* (true Jupiter only)\newline \textbf{17 Mar 1605}*\newline (G 27 Mar) & 8 Mar 526; also Swamikannu Pillai's 12 Mar 1060 or 13 Mar 1155 ({\scriptsize Daniel~\citeyear{daniel1924}})\newline 12 Mar 976 ({\scriptsize Elamkulam, in Aneesh~\citeyear{aneesh2018}})\newline 1060 ({\scriptsize Sankar~\citeyear{sankar1927}})\newline reign 962--1021 ({\scriptsize Ramachandran~\citeyear{puthusseri2023}})\newline c. 10th--11th c. ({\scriptsize Raghava Varier~\citeyear{sii43}})\\
\midrule[0.4pt]
2\hypertarget{record-33}{} & \textbf{Thirunelli copper plate~1}\newline{\scriptsize KCAR 41 \textperiodcentered{} SII 24} & Meenam 8/9; Wednesday; Uthram; Jupiter in Thulam & Day & \textbf{1 Mar 926}* (following-day rule only)\newline \textbf{1 Mar 1021}*\newline \textbf{1 Mar 1116}\newline \textbf{6 Mar 1745}* (default rule only)\newline (G 17 Mar) & 22 Feb 571 or 25 Feb 666 ({\scriptsize Daniel~\citeyear{daniel1924}})\newline 1 Mar 1021; 1 Mar 1105 ({\scriptsize Swamikannu Pillai, in Cammiade and Gopinatha Rao~\citeyear{cammiade1922} and Joseph~\citeyear{joseph1929}})\newline 1 Mar 1116 ({\scriptsize Sankar~\citeyear{sankar1927}})\newline 1005 ({\scriptsize Raghava Varier~\citeyear{sii43}})\newline 1021 ({\scriptsize Narayanan~\citeyear{narayanan_perumals}; Sarkar~\citeyear{sarkar1973}})\newline 1005--1006; 1021 ({\scriptsize Devadevan~\citeyear{devadevan2014}, \citeyear{devadevan2020}})\newline reign 962--1021 ({\scriptsize Ramachandran~\citeyear{puthusseri2023}})\\
\midrule[0.4pt]
3\hypertarget{record-5}{} & \textbf{Cholapuram inscription}\newline{\scriptsize KCAR 89} & \emph{etir \={a}\d{n}\d{t}u} of 301, taken as Kollam 302; Chingam & Month & {\scriptsize year from Chingam:} \textbf{28 Jul -- 27 Aug 1126}\newline {\scriptsize year from Kanni:} \textbf{28 Jul -- 27/28 Aug 1127} & c. latter half of Aug 1125 ({\scriptsize Sundaram Pillai~\citeyear{sundarampillai1895}})\newline Aug 1125, Aug 1126 or Aug 1127 ({\scriptsize Schram~\citeyear{schram1896}})\newline 1125 ({\scriptsize Nagam Aiya~\citeyear{nagamaiya1906}})\newline 1126 ({\scriptsize Ramachandran~\citeyear{puthusseri2023}; Narayanan~\citeyear{narayanan_perumals}})\newline 1126; 1127 ({\scriptsize Sewell~\citeyear{sewell1932}})\newline 1127 ({\scriptsize Subrahmanya Aiyar~\citeyear{tas4}})\newline c. 1127 ({\scriptsize Mahalingam~\citeyear{mahalingam}})\newline Kollam 301, \'{S}aka 1047--1048 ({\scriptsize Rangacharya~\citeyear{rangacharya1919c}})\\
\midrule[0.4pt]
4\hypertarget{record-61}{} & \textbf{Viraraghava copper plate}\newline{\scriptsize KCAR 133 \textperiodcentered{} SII 92} & Meenam 21/22; Saturday; Rohini; Jupiter in Makaram & Day & \textbf{10 Mar 680}*\newline \textbf{11 Mar 775} (default rule only)\newline \textbf{20 Mar 1854}* (default rule and true Jupiter only)\newline (G 1 Apr)\newline {\scriptsize see Section 4.2} & 6 Mar 230, outside the search window ({\scriptsize Daniel~\citeyear{daniel1924}})\newline 15 Mar 1320 ({\scriptsize Kielhorn~\citeyear{kielhorn1900}})\newline Kollam 400 Meenam 21; 1225 ({\scriptsize Elamkulam~\citeyear{elamkulam}})\newline 1225 ({\scriptsize Ramachandran~\citeyear{puthusseri2023}; Narayanan~\citeyear{narayanan_perumals}; Veluthat~\citeyear{veluthat}; Raghava Varier~\citeyear{sii43}})\newline not before the 14th c.; also Keloo Nair's 230 and Burnell's 774 ({\scriptsize Venkayya~\citeyear{venkayya1897}})\\
\midrule[0.4pt]\pagebreak
5\hypertarget{record-24}{} & \textbf{Kottathala Vishnu temple inscription}\newline{\scriptsize KCAR 152} & Kollam 410; Chingam & Month & {\scriptsize year from Chingam:} \textbf{29 Jul -- 28 Aug 1234}\newline {\scriptsize year from Kanni:} \textbf{29 Jul -- 28 Aug 1235} & 1234 ({\scriptsize Ramachandran~\citeyear{puthusseri2023}})\newline 1201--1250 ({\scriptsize TAS VII, ed. Ramanatha Ayyar~\citeyear{tas7}})\\
\midrule[0.4pt]
6\hypertarget{record-28}{} & \textbf{Vellikulangara verse}\newline{\scriptsize SII 31} & Kollam 985 (ka\d{t}apay\={a}di); Wednesday; Dwadashi (tithi 12, half not stated); Chithira; ``si\d{m}har\={a}\'{s}au'' (body not named) & Day & \textbf{4 May 1810}\newline (G 16 May)\newline \textbf{1 Jun 1810}*\newline (G 13 Jun)\tmark{9} & Kollam 905 = 1730 ({\scriptsize Innes~\citeyear{innes1908}; Rangacharya~\citeyear{rangacharya1919b}})\newline 1810 ({\scriptsize Raghava Varier~\citeyear{sii43}})\\
\end{longtable}
\par\smallskip{\scriptsize\setlength{\parskip}{2.5pt plus .5pt}\textbf{Note to Table 5}\par\nopagebreak \tnote{9}\,SII 31: ``si\d{m}har\={a}\'{s}au'' (in Chingam) names no celestial body and is not used. On 1 June, Dwadashi begins only in the evening.\par}

\Needspace{22\baselineskip}
\subsubsection{Era conversions}\label{era-conversions}
{\small Eight entries state an era year or a Kali day with nothing that narrows the date further. We convert all eight, taking each Kali count in both senses. For KCAR 75, each sense gives one of the two published days. The Kurumathur verse (SII 51) states the Kali day 1,451,260 as a ka\d{t}apay\={a}di word (a word whose consonants stand for digits), as the SII editor and \emph{Kerala Archaeological Series} No.~2 (KAS 2; \citealp{kas2}) also give it. Counted as days elapsed (Section 2.2), it is Thursday 19 June 872 CE (Julian), Kollam 47 Midhunam 28 under Parahita, the date given by Aneesh~(\citeyear{aneesh2020}); the 24 May 871 CE of SII XLIII and KAS 2 corresponds to another count, Kali day 1,450,868.\par}\medskip
\hypertarget{table-6}{}
\begin{longtable}{@{}L{0.03\linewidth}L{0.18\linewidth}L{0.20\linewidth}L{0.23\linewidth}L{0.30\linewidth}@{}}
\multicolumn{5}{@{}l}{\textbf{Table 6. Records dated by era conversions} (8 entries)}\\*[3pt]
\toprule Sl. & Record & Elements as read & Computed result & Published dates\\*\midrule
\endfirsthead
\multicolumn{5}{@{}l}{\textbf{Table 6. Records dated by era conversions} (8 entries) (continued)}\\*[3pt]
\toprule Sl. & Record & Elements as read & Computed result & Published dates\\*\midrule
\endhead
\multicolumn{5}{@{}r}{\scriptsize continued}\\\endfoot
\bottomrule\endlastfoot
1\hypertarget{record-44}{} & \textbf{Parthivapuram copper plates}\newline{\scriptsize KCAR 75 \textperiodcentered{} SII 165} & Kali day 1,449,087 & {\scriptsize Kali epoch as day 1:} \textbf{7 Jul 866}\newline {\scriptsize days elapsed:} \textbf{8 Jul 866} & 7 Jul 866 ({\scriptsize Elamkulam~\citeyear{elamkulam}; Sreedhara Menon~\citeyear{sreedharamenon2010}})\newline 8 Jul 866 ({\scriptsize Subrahmanya Aiyar~\citeyear{tas4}; Fleet and Sewell, in Gopinatha Rao~\citeyear{tas1}})\newline 865; 866 ({\scriptsize Narayanan~\citeyear{narayanan_perumals}; his foreword to Veluthat~\citeyear{veluthat}})\newline 866 ({\scriptsize Veluthat~\citeyear{veluthat}; Ramachandran~\citeyear{puthusseri2023}; Raghava Varier~\citeyear{sii43}})\\
\midrule[0.4pt]
2\hypertarget{record-45}{} & \textbf{Suchindram inscription~2}\newline{\scriptsize KCAR 91} & Kollam 320 & \textbf{28 Jul 1144 -- 27 Jul 1145} & 1145 ({\scriptsize Ramachandran~\citeyear{puthusseri2023}})\\
\midrule[0.4pt]
3\hypertarget{record-47}{} & \textbf{Tiruvitamkot temple inscription}\newline{\scriptsize KCAR 134} & Kali day 1,451,191 & {\scriptsize Kali epoch as day 1:} \textbf{10 Apr 872}\newline {\scriptsize days elapsed:} \textbf{11 Apr 872} & 866 ({\scriptsize Ramachandran~\citeyear{puthusseri2023}})\newline c. 866 ({\scriptsize Subrahmanya Aiyar~\citeyear{tas4}})\newline c. 871--872 ({\scriptsize Mahalingam~\citeyear{mahalingam}})\\
\midrule[0.4pt]
4\hypertarget{record-49}{} & \textbf{Kaviyur temple inscription~1}\newline{\scriptsize KCAR 153a \textperiodcentered{} SII 146} & Kali 4051 & {\scriptsize as the current year:}\newline \textbf{23 Mar 949 -- 22 Mar 950}\newline {\scriptsize as years elapsed:}\newline \textbf{23 Mar 950 -- 22/23 Mar 951} & 949 ({\scriptsize Raghava Varier~\citeyear{sii43}})\newline 950 ({\scriptsize Daniel~\citeyear{daniel1924}})\newline 951 ({\scriptsize Narayanan~\citeyear{narayanan_perumals}})\newline Kali 4051 = Kollam 125 ({\scriptsize Elamkulam~\citeyear{elamkulam}})\newline 949--950 ({\scriptsize Gopinatha Rao~\citeyear{tas1}})\\
\midrule[0.4pt]
5\hypertarget{record-50}{} & \textbf{Kaviyur temple inscription~2}\newline{\scriptsize KCAR 153b \textperiodcentered{} SII 147} & Kali 4052 & {\scriptsize as the current year:}\newline \textbf{23 Mar 950 -- 22/23 Mar 951}\newline {\scriptsize as years elapsed:}\newline \textbf{23/24 Mar 951 -- 21/22 Mar 952} & 950 ({\scriptsize Raghava Varier~\citeyear{sii43}})\newline 951 ({\scriptsize Daniel~\citeyear{daniel1924}})\newline 952 ({\scriptsize Narayanan~\citeyear{narayanan_perumals}})\newline 950--951 ({\scriptsize Gopinatha Rao~\citeyear{tas1}})\\
\midrule[0.4pt]
6\hypertarget{record-52}{} & \textbf{Ezhimala Ramantali: Narayankannur stone inscription~1}\newline{\scriptsize KCAR 193 \textperiodcentered{} SII 3} & Kali 4029\,\tmark{10} & {\scriptsize as the current year:}\newline \textbf{23 Mar 927 -- 21/22 Mar 928}\newline {\scriptsize as years elapsed:}\newline \textbf{22/23 Mar 928 -- 22 Mar 929} & 929 ({\scriptsize Narayanan~\citeyear{narayanan_perumals}; Raghava Varier~\citeyear{sii43}})\\
\midrule[0.4pt]
7\hypertarget{record-54}{} & \textbf{Morazha inscription}\newline{\scriptsize SII 13} & Kollam 972 & \textbf{2/3 Aug 1796 -- 1/2 Aug 1797} (year from Chingam)\newline (G 13/14 Aug 1796 -- 12/13 Aug 1797) & 1797 ({\scriptsize Raghava Varier~\citeyear{sii43}})\\
\midrule[0.4pt]
8\hypertarget{record-55}{} & \textbf{Kurumathur verse}\newline{\scriptsize SII 51} & Kali day 1,451,260 (ka\d{t}apay\={a}di word in the verse; the SII editor gives the same count) & {\scriptsize Kali epoch as day 1:} \textbf{18 Jun 872}\newline {\scriptsize days elapsed:} \textbf{19 Jun 872} & 24 May 871 ({\scriptsize Raghava Varier~\citeyear{sii43}, \hyperlink{cite.kas2}{b}})\newline 19 Jun 872 ({\scriptsize Aneesh~\citeyear{aneesh2020}})\newline 837 or 839 ({\scriptsize Pavithran, in Chandran~\citeyear{chandran2022}})\\
\end{longtable}
\par\smallskip{\scriptsize\setlength{\parskip}{2.5pt plus .5pt}\textbf{Note to Table 6}\par\nopagebreak \tnote{10}\,KCAR 193: the SII heading also cites a chronogram as the Kali day 147,471. This number is too short for a count of Kali days in the period searched. We have not decoded the chronogram and use only the Kali year.\par}

\Needspace{16\baselineskip}
\subsubsection{Dates that depend on a reading}\label{reading-dependent}
{\small Sixteen records depend on a reading, and SII 60 is listed with them undated, because its Kali count is in a verse not yet decoded. Each reading tested here has its own row or note, and none is preferred. In six records, the other elements do not settle whether the Kollam year is current or elapsed (KCAR 107, 117, 118, 129, 157, 173). Section 4.2 discusses KCAR 10, 67 and 155.\par}\medskip
\hypertarget{table-7}{}
\begin{longtable}{@{}L{0.025\linewidth}L{0.145\linewidth}L{0.19\linewidth}L{0.145\linewidth}L{0.14\linewidth}L{0.275\linewidth}@{}}
\multicolumn{6}{@{}l}{\textbf{Table 7. Records whose dates depend on a reading} (17 entries)}\\*[3pt]
\toprule Sl. & Record & Elements as read & Reading tested & Computed result & Published dates\\*\midrule
\endfirsthead
\multicolumn{6}{@{}l}{\textbf{Table 7. Records whose dates depend on a reading} (17 entries) (continued)}\\*[3pt]
\toprule Sl. & Record & Elements as read & Reading tested & Computed result & Published dates\\*\midrule
\endhead
\multicolumn{6}{@{}r}{\scriptsize continued}\\\endfoot
\bottomrule\endlastfoot
1\hypertarget{record-56}{} & \textbf{Netumpuram Tali temple inscription~1}\newline{\scriptsize KCAR 10} & Kali 4030; Jupiter in Midhunam &
\multicolumn{2}{l}{\begin{tabular}[t]{@{}L{0.145\linewidth}L{0.14\linewidth}@{}}(a) Kali 4030 as the current year & 22/23 Mar 928 -- 22 Mar 929\\\noalign{\vskip 3pt}
(b) Kali 4030 as years elapsed & 23 Mar 929 -- 22 Mar 930\\\noalign{\vskip 3pt}
(c) Jupiter in Midhunam & 4 Aug 921 -- 24 Mar 923 or 11 Jul 933 -- 3 Dec 934\,\tmark{11}\end{tabular}} &
900 ({\scriptsize Ramachandran~\citeyear{puthusseri2023}, section list; Narayanan~\citeyear{narayanan_perumals}})\newline 923; 929--930 ({\scriptsize Aneesh~\citeyear{aneesh2025}})\\
\midrule[0.4pt]
2\hypertarget{record-58}{} & \textbf{Kollam Rameswaram temple inscription}\newline{\scriptsize KCAR 67 \textperiodcentered{} SII 151} & Kollam 278; Chingam 9/10; Jupiter in Kanni &
\multicolumn{2}{l}{\begin{tabular}[t]{@{}L{0.145\linewidth}L{0.14\linewidth}@{}}(a) Jupiter in Kanni on the day & {\scriptsize year from Kanni:} 5/6 Aug~1103\newline {\scriptsize see Section 4.2}\\\noalign{\vskip 3pt}
(b) Kollam 278 as the year in which Jupiter entered Kanni & 5/6 Aug~1102\newline {\scriptsize sunset rule:} 4/5 Aug~1102\newline {\scriptsize year from Kanni:} 5/6 Aug~1103\end{tabular}} &
may be 4 Aug 1102 ({\scriptsize TAS V, ed. Ramanatha Ayyar~\citeyear{tas5}})\newline 14 Aug 1102 ({\scriptsize Sewell~\citeyear{sewell1932}})\newline 1102 ({\scriptsize Narayanan~\citeyear{narayanan_perumals}; Raghava Varier~\citeyear{sii43}; Devadevan~\citeyear{devadevan2020}})\newline Kollam 278 = 1102 ({\scriptsize Ramachandran~\citeyear{puthusseri2023}})\newline Kollam 278 = 1103 ({\scriptsize Velu Pillai~\citeyear{velupillai1940}})\\
\midrule[0.4pt]
3\hypertarget{record-9}{} & \textbf{Puravasseri temple inscription~3}\newline{\scriptsize KCAR 95 \textperiodcentered{} SII 176} & \emph{etir \={a}\d{n}\d{t}u} of 336 (KCAR: Kollam 337); Edavam 6/7; Saturday; Makayiram &
\multicolumn{2}{l}{\begin{tabular}[t]{@{}L{0.145\linewidth}L{0.14\linewidth}@{}}(a) Kollam 336 (SII) & 29 Apr 1161 (default rule only)\\\noalign{\vskip 3pt}
(b) Kollam 337 (KCAR) & no day\tmark{12}\end{tabular}} &
29 Apr 1161 ({\scriptsize Mahalingam~\citeyear{mahalingam}; Kielhorn~\citeyear{kielhorn1903}; Schram~\citeyear{schram1896}})\newline c. end of May 1161 ({\scriptsize Sundaram Pillai~\citeyear{sundarampillai1895}})\newline 1161 ({\scriptsize Raghava Varier~\citeyear{sii43}})\newline 1162 ({\scriptsize Ramachandran~\citeyear{puthusseri2023}})\\
\midrule[0.4pt]
4\hypertarget{record-60}{} & \textbf{Sri Padmanabhaswamy temple inscription}\newline{\scriptsize KCAR 104 \textperiodcentered{} SII 161} & Kollam 385/386; Jupiter in Karkidakam &
\multicolumn{2}{l}{\begin{tabular}[t]{@{}L{0.145\linewidth}L{0.14\linewidth}@{}}(a) Kollam 385/386 & Jupiter not in Karkidakam\\\noalign{\vskip 3pt}
(b) Jupiter in Karkidakam & 6 Jul 1207 -- 29 Sep 1208\rlap{\,\tmark{13}}\end{tabular}} &
between 23 Oct 1208 and 14 Jan 1209 ({\scriptsize Schram~\citeyear{schram1896}})\newline c. May or Jun 1209 ({\scriptsize Sundaram Pillai~\citeyear{sundarampillai1895}})\newline 1209 ({\scriptsize Ramachandran~\citeyear{puthusseri2023}; Raghava Varier~\citeyear{sii43}; S. A. S. Sarma~\citeyear{sarmasas2022}; Sewell~\citeyear{sewell1932}})\\
\midrule[0.4pt]
5\hypertarget{record-34}{} & \textbf{Karakandeswaram temple inscription}\newline{\scriptsize KCAR 107} & Kollam 395/396; Kumbham &
\multicolumn{2}{l}{\begin{tabular}[t]{@{}L{0.145\linewidth}L{0.14\linewidth}@{}}(a) Kollam 395 & 25 Jan -- 22/23 Feb 1220\\\noalign{\vskip 3pt}
(b) Kollam 396 & 24 Jan -- 22 Feb 1221\end{tabular}} &
1217 ({\scriptsize Subrahmanya Aiyar~\citeyear{tas4}})\newline 1220 ({\scriptsize Ramachandran~\citeyear{puthusseri2023}})\newline c. 1220 ({\scriptsize Mahalingam~\citeyear{mahalingam}})\\
\midrule[0.4pt]
6\hypertarget{record-35}{} & \textbf{Keralapuram inscription}\newline{\scriptsize KCAR 117} & Kollam 491/492; Kumbham 21/22 &
\multicolumn{2}{l}{\begin{tabular}[t]{@{}L{0.145\linewidth}L{0.14\linewidth}@{}}(a) Kollam 491 & 14/15/16 Feb 1316\\\noalign{\vskip 3pt}
(b) Kollam 492 & 14/15 Feb 1317\end{tabular}} &
15 Feb 1316 or 14 Feb 1317 ({\scriptsize Schram~\citeyear{schram1896}})\newline 14 Feb 1317 ({\scriptsize Subrahmanya Aiyar~\citeyear{tas4}})\newline 1316 ({\scriptsize Ramachandran~\citeyear{puthusseri2023}})\newline 1317 ({\scriptsize Sewell~\citeyear{sewell1932}})\\
\midrule[0.4pt]
7\hypertarget{record-36}{} & \textbf{Tiruvitaikkotu temple inscription}\newline{\scriptsize KCAR 118 \textperiodcentered{} SII 178} & Kollam 548/549; Kanni 10/11 &
\multicolumn{2}{l}{\begin{tabular}[t]{@{}L{0.145\linewidth}L{0.14\linewidth}@{}}(a) Kollam 548 & 8/9 Sep 1372\\\noalign{\vskip 3pt}
(b) Kollam 549 & 8/9 Sep 1373\end{tabular}} &
1372 ({\scriptsize Ramachandran~\citeyear{puthusseri2023}; Raghava Varier~\citeyear{sii43}})\newline 1373 ({\scriptsize TAS V, ed. Ramanatha Ayyar~\citeyear{tas5}})\\
\midrule[0.4pt]
8\hypertarget{record-37}{} & \textbf{Inscription on the Madappalli path}\newline{\scriptsize KCAR 129} & Kollam 540/541; Medam 17 &
\multicolumn{2}{l}{\begin{tabular}[t]{@{}L{0.145\linewidth}L{0.14\linewidth}@{}}(a) Kollam 540 & 11/12 Apr 1365\\\noalign{\vskip 3pt}
(b) Kollam 541 & 12 Apr 1366\end{tabular}} &
Kollam 548 = 1373; Kollam 584 ({\scriptsize Gopinatha Rao~\citeyear{tas1}})\\
\midrule[0.4pt]
9\hypertarget{record-48}{} & \textbf{Thirukkurungudi temple bell}\newline{\scriptsize KCAR 144 \textperiodcentered{} SII 172} & Kollam 644 in number words and in the ka\d{t}apay\={a}di word \emph{bhavati} (both books; SII reads 644); KCAR's rendering has 655; Kanni and Vishakham (the king's birth month and star; not used) &
\multicolumn{2}{l}{\begin{tabular}[t]{@{}L{0.145\linewidth}L{0.14\linewidth}@{}}(a) Kollam 644 (SII) & the whole year, 1468--69\\\noalign{\vskip 3pt}
(b) Kollam 655 (KCAR) & the whole year, 1479--80\,\tmark{14}\end{tabular}} &
1469 ({\scriptsize Sewell~\citeyear{sewell1932}})\newline Kollam 644 = 1469 ({\scriptsize Raghava Varier~\citeyear{sii43}})\newline 1480 ({\scriptsize Ramachandran~\citeyear{puthusseri2023}})\\
\midrule[0.4pt]
10\hypertarget{record-42}{} & \textbf{Attur copper plate~2}\newline{\scriptsize KCAR 145 \textperiodcentered{} SII 166} & Kollam 821/822; Meenam 22/23; Friday; Pournami (tithi 15); Uthram; yoga Dh\d{r}ti; kara\d{n}a Bava &
\multicolumn{2}{l}{\begin{tabular}[t]{@{}L{0.145\linewidth}L{0.14\linewidth}@{}}(a) every element as read & no day\\\noalign{\vskip 3pt}
(b) every element except the yoga & 20 Mar 1646*\newline (G 30 Mar)\tmark{15}\end{tabular}} &
1646 ({\scriptsize Ramachandran~\citeyear{puthusseri2023}})\newline Kollam 821 = 1646 ({\scriptsize Raghava Varier~\citeyear{sii43}})\\
\midrule[0.4pt]
11\hypertarget{record-43}{} & \textbf{Tiruvitamkot inscription}\newline{\scriptsize KCAR 149 \textperiodcentered{} SII 169} & Kollam 871/872; Makaram 25; Saturday; Prathipadam (tithi 1, bright half); Chathayam; a yoga written ``patakam'' (neither book says which yoga it is); kara\d{n}a Bava; Jupiter in Kanni &
\multicolumn{2}{l}{\begin{tabular}[t]{@{}L{0.145\linewidth}L{0.14\linewidth}@{}}(a) every element as read & no day\\\noalign{\vskip 3pt}
(b) every element except the yoga and the day number & 25 Jan 1696* (true Jupiter only)\newline (G 4 Feb)\tmark{16}\end{tabular}} &
25 Jan 1696 ({\scriptsize TAS VII, ed. Ramanatha Ayyar~\citeyear{tas7}})\newline 1696 ({\scriptsize Ramachandran~\citeyear{puthusseri2023}; Raghava Varier~\citeyear{sii43}})\\
\midrule[0.4pt]
12\hypertarget{record-51}{} & \textbf{Kantiyur inscription~3}\newline{\scriptsize KCAR 155 \textperiodcentered{} SII 126} & Kali day 1,577,558 (ka\d{t}apay\={a}di word); Medam; Dwitheeya (tithi 2, bright half, in KCAR's rendering); Jupiter in Edavam; Kumbham rising (lagna, not computed) &
\multicolumn{2}{l}{\begin{tabular}[t]{@{}L{0.145\linewidth}L{0.14\linewidth}@{}}(a) every element as read & no day\\\noalign{\vskip 3pt}
(b) every element except the tithi & 1 Apr 1218 {\scriptsize (Kali epoch as day 1)}\newline 2 Apr 1218 {\scriptsize (days elapsed)}\newline {\scriptsize see Section 4.2}\end{tabular}} &
1218 ({\scriptsize Padmanabha Menon, in Gopinatha Rao~\citeyear{tas1}})\newline c. 13th c. ({\scriptsize Raghava Varier~\citeyear{sii43}})\\
\midrule[0.4pt]
13\hypertarget{record-25}{} & \textbf{Trikkunnappuzha Sastha temple inscriptions}\newline{\scriptsize KCAR 157 \textperiodcentered{} SII 128} & (1) Kollam 931/932; Makaram 27; Meenam rising (lagna, not computed)\newline (2) Kollam 807/808; Medam 9\,\tmark{17} &
\multicolumn{2}{l}{\begin{tabular}[t]{@{}L{0.145\linewidth}L{0.14\linewidth}@{}}(1a) Kollam 931 & 26 Jan 1756\newline (G 6 Feb)\\\noalign{\vskip 3pt}
(1b) Kollam 932 & 25 Jan 1757\newline (G 5 Feb)\\\noalign{\vskip 3pt}
(2a) Kollam 807 & 5/6 Apr 1632\newline (G 15/16 Apr)\\\noalign{\vskip 3pt}
(2b) Kollam 808 & 6 Apr 1633\newline (G 16 Apr)\end{tabular}} &
1756 ({\scriptsize Ramachandran~\citeyear{puthusseri2023}; Narayanan~\citeyear{narayanan_perumals}; Raghava Varier~\citeyear{sii43}})\\
\midrule[0.4pt]
14\hypertarget{record-38}{} & \textbf{Palayur church copper plate}\newline{\scriptsize KCAR 173 \textperiodcentered{} SII 78} & Kollam 781/782; Kumbham &
\multicolumn{2}{l}{\begin{tabular}[t]{@{}L{0.145\linewidth}L{0.14\linewidth}@{}}(a) Kollam 781 & 28 Jan -- 25/26 Feb 1606\newline (G 7 Feb -- 7/8 Mar)\\\noalign{\vskip 3pt}
(b) Kollam 782 & 28 Jan -- 26 Feb 1607\newline (G 7 Feb -- 8 Mar)\end{tabular}} &
1606 ({\scriptsize Ramachandran~\citeyear{puthusseri2023}; Raghava Varier~\citeyear{sii43}; Rincy et~al.~\citeyear{rincy2023}})\\
\midrule[0.4pt]
15\hypertarget{record-53}{} & \textbf{Tiruvanparisaram inscription}\newline{\scriptsize KCAR 209 \textperiodcentered{} SII 170} & Kollam 304 (KCAR; SII heading) or 341 (SII text) &
\multicolumn{2}{l}{\begin{tabular}[t]{@{}L{0.145\linewidth}L{0.14\linewidth}@{}}(a) Kollam 304 & 27/28 Jul 1128 -- 27 Jul 1129\\\noalign{\vskip 3pt}
(b) Kollam 341 & 28 Jul 1165 -- 27/28 Jul 1166\end{tabular}} &
1129 ({\scriptsize Ramachandran~\citeyear{puthusseri2023}; Raghava Varier~\citeyear{sii43}})\\
\midrule[0.4pt]
16\hypertarget{record-126}{} & \textbf{Inthianur inscription, side~2}\newline{\scriptsize SII 54} & Jupiter in Chingam (the word for Jupiter is broken on the page) & the broken word read as Jupiter & {\scriptsize 128 stays of Jupiter in the sign between 500 and 2025~CE} & c. 10th--11th c. ({\scriptsize Raghava Varier~\citeyear{sii43}})\\
\midrule[0.4pt]
17\hypertarget{record-63}{} & \textbf{Nannammukku verse}\newline{\scriptsize SII 60} & a Kali count in a verse; not decoded & Kali count not decoded & not dated\tmark{18} & 55th day in 1828 ({\scriptsize Raghava Varier~\citeyear{sii43}})\\
\end{longtable}
\par\Needspace{12\baselineskip}\smallskip{\scriptsize\setlength{\parskip}{2.5pt plus .5pt}\textbf{Notes to Table 7}\par\nopagebreak \tnote{11}\,KCAR 10: see Section 4.2. Row (c) gives the stays of Jupiter in Midhunam nearest before and after Kali 4030. Within the first range in (c), neither mean nor true Jupiter is in Midhunam from 18 November 921 to 26 January 922 CE or from 23 to 25 January 923 CE. \par \tnote{12}\,KCAR 95: the year is written as the \emph{etir \={a}\d{n}\d{t}u} of 336. SII takes it as 336 and KCAR as 337. No day fits in 337 or 338. \par \tnote{13}\,KCAR 104: KCAR's rendering has 384 in its first line and 385 in its last; both texts have 385. In Kollam 384, Jupiter is in Karkidakam until 29 September 1208 CE (mean Jupiter only). Reading (b) shows the stay of Jupiter in Karkidakam nearest to the written year. The conflict between the year and Jupiter's sign remains open. \par \tnote{14}\,KCAR 144: the number words give 644; KCAR's rendering adds ten and one to it and gives 655. \par \tnote{15}\,KCAR 145: no day in 500--2025 CE has the stated yoga with the month, day and nak\d{s}atra, so the date depends on setting the yoga aside. Our yoga calculation has not been checked independently. \par \tnote{16}\,KCAR 149: 25 January is day 27 of Makaram under the default rule and day 26 under the following-day rule. TAS VII gives the same date, notes that the day was Tai (Makaram) 27, and reads the yoga as Parigha, which is also the yoga we calculate for that day. \par \tnote{17}\,KCAR 157: SII prints three texts. Statement (1) is from text I and statement (2) from text III, so they need not have one date; they share one entry because SII prints them under one number. \par \tnote{18}\,SII 60: the SII heading gives the 55th day in 1828 CE but prints no Kali number, and a trial decoding of the opening words of the verse does not give that year.\par}

\Needspace{16\baselineskip}
\subsubsection{Recurring elements, no usable era year}\label{recurring-elements}
{\small The 65 entries of Table 8 state no usable era year or Kali count, and their elements hold many times between 500 and 2025 CE. The table gives the number of occasions for each entry and shows those nearest the published dates.

For example, the Kinalur record (KCAR 128) states Medam, a Wednesday, Avittam and Jupiter in Makaram. All four hold on 47 days. Aneesh's 17 April 1107 CE \citep{aneesh2025} is one of them. Narayanan's 22 February 1083 CE \citep{narayanan_perumals} is not, because it is not in Medam, but the elements hold on 12 April of the same year. Choosing one of the 47 days needs other evidence, such as a regnal year, which this paper does not use.\par}\medskip
\Needspace{14\baselineskip}
\hypertarget{table-8}{}
\begin{longtable}{@{}L{0.03\linewidth}L{0.18\linewidth}L{0.20\linewidth}L{0.23\linewidth}L{0.30\linewidth}@{}}
\multicolumn{5}{@{}p{0.97\linewidth}}{\raggedright\textbf{Table 8. Recurring elements: no usable era year stated} (65 entries, 64 records). The line in bold counts all the occasions. The dates below it are those nearest the published dates; every other occasion is equally allowed. They are given as days where the elements fix a day, and otherwise as years. ``Nearest to'' = the nearest occasion before and after a published date that contains none. The counting rules are given below the table.}\\*[3pt]
\toprule Sl. & Record & Elements as read & Computed occasions (500--2025~CE) & Published dates\\*\midrule
\endfirsthead
\multicolumn{5}{@{}l}{\textbf{Table 8. Recurring elements: no usable era year stated} (65 entries, 64 records) (continued)}\\*[3pt]
\toprule Sl. & Record & Elements as read & Computed occasions (500--2025~CE) & Published dates\\*\midrule
\endhead
\multicolumn{5}{@{}r}{\scriptsize continued}\\\endfoot
\bottomrule\endlastfoot
1\hypertarget{record-64}{} & \textbf{Avittattur temple inscription}\newline{\scriptsize KCAR 11 \textperiodcentered{} SII 119} & Vrischikam; Jupiter in Kanni & \occ {\scriptsize \textbf{198 months in all}}\occhead \occ 901, 912 \rem{(nearest to 903)}\occ 925 & 903 ({\scriptsize Ramachandran~\citeyear{puthusseri2023}, section list; Narayanan~\citeyear{narayanan_perumals}; Raghava Varier~\citeyear{sii43}})\newline c. 925--926 ({\scriptsize Devadevan~\citeyear{devadevan2014}, \citeyear{devadevan2020}})\\
\midrule[0.4pt]
2\hypertarget{record-65}{} & \textbf{Thrikkakkara temple inscription~2}\newline{\scriptsize KCAR 19 \textperiodcentered{} SII 97} & Medam; Jupiter in Meenam & \occ {\scriptsize \textbf{165 months in all}}\occhead \occ 943, 955 \rem{(nearest to 953)}\occ 955, 967 \rem{(nearest to 965)} & 953 ({\scriptsize Ramachandran~\citeyear{puthusseri2023}, section list; Narayanan~\citeyear{narayanan_perumals}; Raghava Varier~\citeyear{sii43}})\newline 965 ({\scriptsize Subrahmanya Aiyar~\citeyear{tas3}})\\
\midrule[0.4pt]
3\hypertarget{record-66}{} & \textbf{Chembra temple inscription}\newline{\scriptsize KCAR 20 \textperiodcentered{} SII 16} & Makaram; Jupiter in Medam & \occ {\scriptsize \textbf{165 months in all}}\occhead \occ 955--56 & 955 ({\scriptsize Raghava Varier~\citeyear{sii43}})\newline 956 ({\scriptsize Ramachandran~\citeyear{puthusseri2023}, section list})\newline 954--955 ({\scriptsize Devadevan~\citeyear{devadevan2014}, \citeyear{devadevan2020}})\\
\midrule[0.4pt]
4\hypertarget{record-67}{} & \textbf{Thrikkakkara temple inscription~3}\newline{\scriptsize KCAR 21 \textperiodcentered{} SII 98} & Jupiter in Chingam & \occ {\scriptsize \textbf{128 stays of Jupiter in the sign}}\occhead \occ 959--60\occ 971--72 & 959 ({\scriptsize Ramachandran~\citeyear{puthusseri2023}, section list; Narayanan~\citeyear{narayanan_perumals}; Raghava Varier~\citeyear{sii43}})\newline may be 971 ({\scriptsize Subrahmanya Aiyar~\citeyear{tas3}})\\
\midrule[0.4pt]
5\hypertarget{record-68}{} & \textbf{Netumpuram Tali temple inscription~2}\newline{\scriptsize KCAR 22 \textperiodcentered{} SII 71} & Jupiter in Kanni & \occ {\scriptsize \textbf{128 stays of Jupiter in the sign}}\occhead \occ 960--61 & 960 ({\scriptsize Ramachandran~\citeyear{puthusseri2023}, section list; Narayanan~\citeyear{narayanan_perumals}; Raghava Varier~\citeyear{sii43}})\\
\midrule[0.4pt]
6\hypertarget{record-69}{} & \textbf{Thrikkakkara temple inscription~4}\newline{\scriptsize KCAR 23 \textperiodcentered{} SII 99} & Dhanu; Jupiter in Kanni & \occ {\scriptsize \textbf{188 months in all}}\occhead \occ 960 & 960 ({\scriptsize Ramachandran~\citeyear{puthusseri2023}, section list; Narayanan~\citeyear{narayanan_perumals}; Raghava Varier~\citeyear{sii43}})\\
\midrule[0.4pt]
7\hypertarget{record-70}{} & \textbf{Thrikkakkara temple inscription~5}\newline{\scriptsize KCAR 25 \textperiodcentered{} SII 100} & Karkidakam; Jupiter in Edavam & \occ {\scriptsize \textbf{197 months in all}}\occhead \occ 968\occ 1004 & 968 ({\scriptsize Narayanan~\citeyear{narayanan_perumals}; Raghava Varier~\citeyear{sii43}})\newline 1004\,\tmark{19} ({\scriptsize Subrahmanya Aiyar~\citeyear{tas3}})\newline reign 962--1021 ({\scriptsize Ramachandran~\citeyear{puthusseri2023}})\\
\midrule[0.4pt]
8\hypertarget{record-71}{} & \textbf{Thrikkakkara temple inscription~6}\newline{\scriptsize KCAR 27 \textperiodcentered{} SII 101} & Vrischikam 7/8; Jupiter in Makaram & \occ {\scriptsize \textbf{442 days in all}}\occhead \occ 28/29~Oct~525 \rem{(mean Jupiter~only)}\occ 1/2~Nov~965 \rem{(true Jupiter~only)} and\newline 31~Oct/1/2~Nov~976 \rem{(mean Jupiter~only)} \rem{(nearest to 975, 974--975)}\occ 31~Oct/1/2~Nov~976 \rem{(mean Jupiter~only)}\occ 1/2~Nov~1000 & 525 ({\scriptsize Daniel~\citeyear{daniel1924}})\newline 975 ({\scriptsize Narayanan~\citeyear{narayanan_perumals}; Raghava Varier~\citeyear{sii43}})\newline 1000 ({\scriptsize Swamikannu Pillai, in Gopinatha Rao~\citeyear{tas2}})\newline 974--975; 975--976 ({\scriptsize Devadevan~\citeyear{devadevan2014}, \citeyear{devadevan2020}})\newline reign 962--1021 ({\scriptsize Ramachandran~\citeyear{puthusseri2023}})\\
\midrule[0.4pt]
9\hypertarget{record-72}{} & \textbf{Netumpuram Tali temple inscription~3}\newline{\scriptsize KCAR 28 \textperiodcentered{} SII 72} & Jupiter in Thulam & \occ {\scriptsize \textbf{128 stays of Jupiter in the sign}}\occhead \occ 973--74, 984--86 \rem{(nearest to 978)}\occ 996--98 & 978 ({\scriptsize Raghava Varier~\citeyear{sii43}})\newline 996 ({\scriptsize Narayanan~\citeyear{narayanan_perumals}})\newline reign 962--1021 ({\scriptsize Ramachandran~\citeyear{puthusseri2023}})\\
\midrule[0.4pt]
10\hypertarget{record-73}{} & \textbf{Thrikkatithanam temple inscription~1}\newline{\scriptsize KCAR 29 \textperiodcentered{} SII 139} & Thulam; Jupiter in Edavam & \occ {\scriptsize \textbf{160 months in all}}\occhead \occ 577\occ 968, 980 \rem{(nearest to 975)}\occ 980, 992 \rem{(nearest to 991)}\occ 992 & 577 ({\scriptsize Daniel~\citeyear{daniel1924}})\newline 975 ({\scriptsize Raghava Varier~\citeyear{sii43}})\newline 991 ({\scriptsize Narayanan~\citeyear{narayanan_perumals}})\newline 991? ({\scriptsize Sewell~\citeyear{sewell1932}})\newline 992 ({\scriptsize Swamikannu Pillai, in Gopinatha Rao~\citeyear{tas2}; Rangacharya~\citeyear{rangacharya1919c}})\newline reign 962--1021 ({\scriptsize Ramachandran~\citeyear{puthusseri2023}})\\
\midrule[0.4pt]
11\hypertarget{record-74}{} & \textbf{Thrikkakkara temple inscription~7}\newline{\scriptsize KCAR 35 \textperiodcentered{} SII 102} & Vrischikam 20/21; Jupiter in Dhanu & \occ {\scriptsize \textbf{418 days in all}}\occhead \occ 11/12~Nov~595 \rem{(mean Jupiter~only)}\occ 14/15/16~Nov~987, 14/15/16~Nov~999 \rem{(nearest to 993)}\occ 14/15/16~Nov~999, 15/16~Nov~1011 \rem{(nearest to 1009)}\occ 15/16~Nov~1011\occ {\scriptsize sunset rule:} 14~Nov~1011 \rem{(the published day)} & 14 Nov 1011 ({\scriptsize Swamikannu Pillai, in Gopinatha Rao~\citeyear{tas2}})\newline 595 ({\scriptsize Daniel~\citeyear{daniel1924}})\newline 993 ({\scriptsize Raghava Varier~\citeyear{sii43}})\newline 1009 ({\scriptsize Narayanan~\citeyear{narayanan_perumals}})\newline reign 962--1021 ({\scriptsize Ramachandran~\citeyear{puthusseri2023}})\\
\midrule[0.4pt]
12\hypertarget{record-75}{} & \textbf{Thrikkakkara temple inscription~8}\newline{\scriptsize KCAR 36 \textperiodcentered{} SII 105} & Makaram; Jupiter in Kumbham & \occ {\scriptsize \textbf{187 months in all}}\occhead \occ 585--86, 586--87\occ 989--90, 1001--02\newline\makebox[0pt][l]{\scriptsize (nearest to 992, 993, 992--993, 999, 999--1000)} & Oct 992 ({\scriptsize Swamikannu Pillai, in Subrahmanya Aiyar~\citeyear{tas3}})\newline 993 ({\scriptsize Raghava Varier~\citeyear{sii43}})\newline 999 ({\scriptsize Narayanan~\citeyear{narayanan_perumals}})\newline 585--586 ({\scriptsize Daniel~\citeyear{daniel1924}})\newline 992--993; 999--1000 ({\scriptsize Devadevan~\citeyear{devadevan2014}, \citeyear{devadevan2020}})\newline reign 962--1021 ({\scriptsize Ramachandran~\citeyear{puthusseri2023}})\\
\midrule[0.4pt]
13\hypertarget{record-76}{} & \textbf{Perunna temple inscription~2}\newline{\scriptsize KCAR 37 \textperiodcentered{} SII 133} & Edavam; Jupiter in Edavam & \occ {\scriptsize \textbf{177 months in all}}\occhead \occ 518\occ 992, 1004 \rem{(nearest to 995)}\occ 1004, 1016 \rem{(nearest to 1011)}\occ 1016 & 22 May 1016 ({\scriptsize Swamikannu Pillai, in Gopinatha Rao~\citeyear{tas2}})\newline 518 ({\scriptsize Daniel~\citeyear{daniel1924}})\newline 995 ({\scriptsize Raghava Varier~\citeyear{sii43}})\newline 995? or 1011? ({\scriptsize Narayanan~\citeyear{narayanan_perumals}})\newline reign 962--1021 ({\scriptsize Ramachandran~\citeyear{puthusseri2023}})\\
\midrule[0.4pt]
14\hypertarget{record-77}{} & \textbf{Kulattur temple inscription}\newline{\scriptsize KCAR 40 \textperiodcentered{} SII 42} & Jupiter in Makaram & \occ {\scriptsize \textbf{129 stays of Jupiter in the sign}}\occhead \occ 1000--01 & 1000 ({\scriptsize Raghava Varier~\citeyear{sii43}})\newline reign 962--1021 ({\scriptsize Ramachandran~\citeyear{puthusseri2023}})\\
\midrule[0.4pt]
15\hypertarget{record-78}{} & \textbf{Thirunelli copper plate~2}\newline{\scriptsize KCAR 42 \textperiodcentered{} SII 25} & Makaram; Jupiter in Chingam & \occ {\scriptsize \textbf{171 months in all}}\occhead \occ 532--33\occ 1006--07\occ 1007--08 & 1006 ({\scriptsize Raghava Varier~\citeyear{sii43}})\newline 1008 ({\scriptsize Narayanan~\citeyear{narayanan_perumals}})\newline 532--533 ({\scriptsize Daniel~\citeyear{daniel1924}})\newline reign 962--1021 ({\scriptsize Ramachandran~\citeyear{puthusseri2023}})\\
\midrule[0.4pt]
16\hypertarget{record-79}{} & \textbf{Thrikkakkara temple inscription~9}\newline{\scriptsize KCAR 43 \textperiodcentered{} SII 104} & Jupiter in Meenam & \occ {\scriptsize \textbf{129 stays of Jupiter in the sign}}\occhead \occ 1002--03, 1014--15 \rem{(nearest to 1004, 1009)}\occ 1002--03\occ 1025--27 & may be Oct 1026 ({\scriptsize Swamikannu Pillai, in Gopinatha Rao~\citeyear{tas2}})\newline 1004; 1003 ({\scriptsize Narayanan~\citeyear{narayanan_perumals}})\newline 1009 ({\scriptsize Raghava Varier~\citeyear{sii43}})\newline 1003--1004 ({\scriptsize Devadevan~\citeyear{devadevan2014}, \citeyear{devadevan2020}})\newline reign 962--1021 ({\scriptsize Ramachandran~\citeyear{puthusseri2023}})\\
\midrule[0.4pt]
17\hypertarget{record-80}{} & \textbf{Irinnalakkuta temple inscription}\newline{\scriptsize KCAR 44 \textperiodcentered{} SII 86} & Jupiter in Karkidakam & \occ {\scriptsize \textbf{129 stays of Jupiter in the sign}}\occhead \occ 993--95, 1005--07 \rem{(nearest to 1000)} & c. 1000 ({\scriptsize Veluthat~\citeyear{veluthat}})\newline reign 962--1021 ({\scriptsize Ramachandran~\citeyear{puthusseri2023}})\newline c. 901--1000 ({\scriptsize Narayanan~\citeyear{narayanan_perumals}})\newline c. 10th c. ({\scriptsize Raghava Varier~\citeyear{sii43}})\\
\midrule[0.4pt]
18\hypertarget{record-81}{} & \textbf{Thrikkatithanam temple inscription~6}\newline{\scriptsize KCAR 47 \textperiodcentered{} SII 144} & Medam (the Sun's entry); Jupiter in Thulam & \occ {\scriptsize \textbf{131 days in all}}\occhead \occ 23~Mar~1009, 23~Mar~1021 \rem{(nearest to 1010)} & 1010 ({\scriptsize Raghava Varier~\citeyear{sii43}})\newline reign 962--1021 ({\scriptsize Ramachandran~\citeyear{puthusseri2023}})\\
\midrule[0.4pt]
19\hypertarget{record-82}{} & \textbf{Pullur Kotavalam temple inscription}\newline{\scriptsize KCAR 49 \textperiodcentered{} SII 2} & Jupiter in Karkidakam (same statement as KCAR 195) & \occ {\scriptsize \textbf{129 stays of Jupiter in the sign}}\occhead \occ 1017--18, 1029--30 \rem{(nearest to 1020)} & 1020 ({\scriptsize Raghava Varier~\citeyear{sii43}; Narayanan, in Rajesh~\citeyear{rajesh2022}})\newline reign 962--1021 ({\scriptsize Ramachandran~\citeyear{puthusseri2023}})\\
\midrule[0.4pt]
20\hypertarget{record-83}{} & \textbf{Eramam Chalappuram temple inscription}\newline{\scriptsize KCAR 50 \textperiodcentered{} SII 14} & Jupiter in Karkidakam & \occ {\scriptsize \textbf{129 stays of Jupiter in the sign}}\occhead \occ 1017--18, 1029--30 \rem{(nearest to 1020)} & 1020 ({\scriptsize Narayanan~\citeyear{narayanan_perumals}; Raghava Varier~\citeyear{sii43}})\newline reign 962--1021 ({\scriptsize Ramachandran~\citeyear{puthusseri2023}})\\
\midrule[0.4pt]
21\hypertarget{record-84}{} & \textbf{Thrikkakkara temple inscription~10}\newline{\scriptsize KCAR 51 \textperiodcentered{} SII 103} & Jupiter in Chingam & \occ {\scriptsize \textbf{128 stays of Jupiter in the sign}}\occhead \occ 544--45\occ 1018--19, 1030--31 \rem{(nearest to 1020)}\occ 1030--31\occ 1030--31, 1042--43 \rem{(nearest to 1036)} & 1036; also Swamikannu Pillai's may be Jul 1031 ({\scriptsize Gopinatha Rao~\citeyear{tas2}})\newline 545 ({\scriptsize Daniel~\citeyear{daniel1924}})\newline 1020 ({\scriptsize Narayanan~\citeyear{narayanan_perumals}; Raghava Varier~\citeyear{sii43}})\newline reign 962--1021 ({\scriptsize Ramachandran~\citeyear{puthusseri2023}})\\
\midrule[0.4pt]
22\hypertarget{record-85}{} & \textbf{Thrikkakkara temple inscription~11}\newline{\scriptsize KCAR 52 \textperiodcentered{} SII 106} & Kanni; Jupiter in Medam; the deity's year, the \emph{etir \={a}\d{n}\d{t}u} of 3705 (era not known; not used)\tmark{20} & \occ {\scriptsize \textbf{147 months in all}}\occhead \occ 1050 & c. 1050 ({\scriptsize Narayanan~\citeyear{narayanan_perumals}})\newline reign 962--1021 ({\scriptsize Ramachandran~\citeyear{puthusseri2023}})\newline 1201--1300 ({\scriptsize Subrahmanya Aiyar~\citeyear{tas3}})\newline c. 13th--14th c. ({\scriptsize Raghava Varier~\citeyear{sii43}})\\
\midrule[0.4pt]
23\hypertarget{record-86}{} & \textbf{Thiruvanchikkalam Siva temple inscription}\newline{\scriptsize KCAR 58 \textperiodcentered{} SII 89} & Jupiter in Dhanu & \occ {\scriptsize \textbf{129 stays of Jupiter in the sign}}\occhead \occ 1034--35, 1046--47 \rem{(nearest to 1036)} & c. 1036 ({\scriptsize Narayanan~\citeyear{narayanan_perumals}})\newline reign 1021--1036 ({\scriptsize Ramachandran~\citeyear{puthusseri2023}})\newline ``c. 1-12th century CE'' ({\scriptsize Raghava Varier~\citeyear{sii43}})\\
\midrule[0.4pt]
24\hypertarget{record-87}{} & \textbf{Parampan Tali stone inscription~1}\newline{\scriptsize KCAR 60 \textperiodcentered{} SII 77} & Edavam; Jupiter in Makaram & \occ {\scriptsize \textbf{142 months in all}}\occhead \occ 1036, 1048 \rem{(nearest to 1041)}\occ 1083, 1095 \rem{(nearest to 1089)} & 1041 ({\scriptsize Raghava Varier~\citeyear{sii43}})\newline c. 1089 ({\scriptsize Narayanan~\citeyear{narayanan_perumals}})\newline reign 1036--1089 ({\scriptsize Ramachandran~\citeyear{puthusseri2023}})\\
\midrule[0.4pt]
25\hypertarget{record-88}{} & \textbf{Nallur Siva temple inscription}\newline{\scriptsize KCAR 61 \textperiodcentered{} SII 48} & Jupiter in Dhanu & \occ {\scriptsize \textbf{129 stays of Jupiter in the sign}}\occhead \occ 1046--47, 1058--59 \rem{(nearest to 1049)}\occ 1082--83, 1094--95 \rem{(nearest to 1089)} & 1049 ({\scriptsize Raghava Varier~\citeyear{sii43}})\newline c. 1089 ({\scriptsize Narayanan~\citeyear{narayanan_perumals}})\newline reign 1036--1089 ({\scriptsize Ramachandran~\citeyear{puthusseri2023}})\\
\midrule[0.4pt]
26\hypertarget{record-89}{} & \textbf{Thrikkatithanam temple inscription~7}\newline{\scriptsize KCAR 62 \textperiodcentered{} SII 145} & Karkidakam; Jupiter in Meenam & \occ {\scriptsize \textbf{154 months in all}}\occhead \occ 1050 & c. 1050 ({\scriptsize Narayanan~\citeyear{narayanan_perumals}; Veluthat~\citeyear{veluthat}})\newline reign 1036--1089 ({\scriptsize Ramachandran~\citeyear{puthusseri2023}})\newline 1001--1100 ({\scriptsize TAS V, ed. Ramanatha Ayyar~\citeyear{tas5}})\newline c. 10th c. ({\scriptsize Raghava Varier~\citeyear{sii43}})\\
\midrule[0.4pt]
27\hypertarget{record-90}{} & \textbf{Tiruvalur Siva temple inscription}\newline{\scriptsize KCAR 63 \textperiodcentered{} SII 95} & Jupiter in Makaram & \occ {\scriptsize \textbf{129 stays of Jupiter in the sign}}\occhead \occ 1083--84, 1095--96 \rem{(nearest to 1092)} & 1092 ({\scriptsize Narayanan~\citeyear{narayanan_perumals}})\newline reign 1089--1122 ({\scriptsize Ramachandran~\citeyear{puthusseri2023}})\newline c. 12th c. ({\scriptsize Raghava Varier~\citeyear{sii43}})\newline may be 1001--1200 ({\scriptsize Subrahmanya Aiyar~\citeyear{tas4}})\\
\midrule[0.4pt]
28\hypertarget{record-91}{} & \textbf{Perunna temple inscription~3}\newline{\scriptsize KCAR 64 \textperiodcentered{} SII 134} & Vrischikam; Jupiter in Karkidakam\tmark{21} & \occ {\scriptsize \textbf{189 months in all}}\occhead \occ 1089, 1100 \rem{(nearest to 1099)} & 1099 ({\scriptsize Narayanan~\citeyear{narayanan_perumals}})\newline reign 1089--1122 ({\scriptsize Ramachandran~\citeyear{puthusseri2023}})\newline c. 1001--1100 ({\scriptsize Ramanatha Ayyar~\citeyear{ramanathaayyar1926}})\newline c. 11th--12th c. ({\scriptsize Raghava Varier~\citeyear{sii43}})\\
\midrule[0.4pt]
29\hypertarget{record-92}{} & \textbf{Netumpuram Tali temple inscription~4}\newline{\scriptsize KCAR 65} & Meenam; Jupiter in Karkidakam & \occ {\scriptsize \textbf{145 months in all}} & reign 1089--1122 ({\scriptsize Ramachandran~\citeyear{puthusseri2023}})\\
\midrule[0.4pt]
30\hypertarget{record-93}{} & \textbf{Netumpuram Tali temple inscription~5}\newline{\scriptsize KCAR 66 \textperiodcentered{} SII 75} & (1) Jupiter in Karkidakam, stated twice\newline (2) Jupiter in Chingam & \occ {\scriptsize (1) \textbf{129 stays of Jupiter in the sign}}\occ {\scriptsize (2) \textbf{128 stays of Jupiter in the sign}}\occhead \occ (1) 1088--90\occ (2) 1089--91 & 1090 ({\scriptsize Narayanan~\citeyear{narayanan_perumals}})\newline reign 1089--1122 ({\scriptsize Ramachandran~\citeyear{puthusseri2023}})\newline c. 11th--12th c. ({\scriptsize Raghava Varier~\citeyear{sii43}})\\
\midrule[0.4pt]
31\hypertarget{record-94}{} & \textbf{Ayiranikkulam temple inscription~3}\newline{\scriptsize KCAR 71 \textperiodcentered{} SII 117} & Vrischikam; Jupiter in Kumbham & \occ {\scriptsize \textbf{187 months in all}} & reign 1089--1122 ({\scriptsize Ramachandran~\citeyear{puthusseri2023}})\newline 901--1000 ({\scriptsize Narayanan~\citeyear{narayanan_perumals}})\newline c. 12th--13th c. ({\scriptsize Raghava Varier~\citeyear{sii43}})\\
\midrule[0.4pt]
32\hypertarget{record-95}{} & \textbf{Paliyam copper plates}\newline{\scriptsize KCAR 77} & Makaram; Pau\d{s}a (am\={a}nta); Thursday; Makayiram & \occ {\scriptsize \textbf{177 days in all}}\occhead \occ 30~Dec~868\occ 28~Dec~898*\occ 29~Dec~925*\occ 29~Dec~925*, 26~Dec~939* \rem{(nearest to 929)} & 30 Dec 868 ({\scriptsize Swamikannu Pillai, in Gopinatha Rao~\citeyear{tas1}; Sewell~\citeyear{sewell1932}})\newline 28 Dec 898 ({\scriptsize Narayanan~\citeyear{narayanan_perumals}})\newline 29 Dec 925; 929 ({\scriptsize Elamkulam, in Narayanan~\citeyear{narayanan_perumals} and Suresh~\citeyear{suresh2024}})\newline 898 ({\scriptsize Ramachandran~\citeyear{puthusseri2023}})\newline 925; also Narayanan's 898 ({\scriptsize Suresh~\citeyear{suresh2024}})\newline 925 ({\scriptsize Sreedhara Menon~\citeyear{sreedharamenon2010}})\\
\midrule[0.4pt]
33\hypertarget{record-96}{} & \textbf{Puravasseri temple inscription~2}\newline{\scriptsize KCAR 94 \textperiodcentered{} SII 175} & year lost (Kollam 336? in KCAR's rendering); Edavam; Saturday; Makayiram & \occ {\scriptsize \textbf{516 days in all}}\occhead \occ 29~Apr~1161 & 29 Apr 1161 ({\scriptsize Schram~\citeyear{schram1896}})\newline Kollam 336? ({\scriptsize Ramachandran~\citeyear{puthusseri2023}})\newline c. 1101--1200 ({\scriptsize Mahalingam~\citeyear{mahalingam}})\newline c. 14th--15th c. ({\scriptsize Raghava Varier~\citeyear{sii43}})\\
\midrule[0.4pt]
34\hypertarget{record-97}{} & \textbf{Thiruvambadi inscription}\newline{\scriptsize KCAR 99} & Dhanu; Jupiter in Karkidakam & \occ {\scriptsize \textbf{172 months in all}}\occhead \occ 1183 \rem{(Kollam 359)}\occ 1184, 1195 \rem{(nearest to Kollam 365)}\occ 1195 \rem{(Kollam 371)}\occ 1195, 1207 \rem{(nearest to 1196)} & Kollam 359 Dhanu 3\,\tmark{19} ({\scriptsize Elamkulam~\citeyear{elamkulam}})\newline 1196 ({\scriptsize Ramachandran~\citeyear{puthusseri2023}; S. A. S. Sarma~\citeyear{sarmasas2022}})\newline Kollam 359, probably; also Sundaram Pillai's Kollam 365 and TAS III's Kollam 371 ({\scriptsize Velu Pillai~\citeyear{velupillai1940}})\\
\midrule[0.4pt]
35\hypertarget{record-98}{} & \textbf{Mithranandapuram inscription}\newline{\scriptsize KCAR 101} & Kumbham 1/2; Jupiter in Karkidakam & \occ {\scriptsize \textbf{293 days in all}}\occhead \occ 24/25/26~Jan~1196 & may be 23 or 24 Jan 1196 ({\scriptsize Subrahmanya Aiyar~\citeyear{tas3}})\newline Kollam 371 Kumbham 1 ({\scriptsize Elamkulam~\citeyear{elamkulam}})\newline 1196 ({\scriptsize Ramachandran~\citeyear{puthusseri2023}})\\
\midrule[0.4pt]
36\hypertarget{record-99}{} & \textbf{Vellalur inscription}\newline{\scriptsize KCAR 105 \textperiodcentered{} SII 154} & Thulam; Jupiter in Makaram & \occ {\scriptsize \textbf{196 months in all}}\occhead \occ 1213, 1214 & Kollam 389 Thulam ({\scriptsize Elamkulam~\citeyear{elamkulam}})\newline 1214 ({\scriptsize Ramachandran~\citeyear{puthusseri2023}})\newline c. 13th--14th c. ({\scriptsize Raghava Varier~\citeyear{sii43}})\\
\midrule[0.4pt]
37\hypertarget{record-100}{} & \textbf{Tiruvalla copper plates}\newline{\scriptsize KCAR 120 \textperiodcentered{} SII 148} & (1) Makaram; Wednesday; Vishakham; Jupiter in Thulam\newline (2) Karkidakam; Thiruvathira; Jupiter in Medam\newline (3) Medam; Jupiter in Midhunam\newline (4) Dhanu; Jupiter in Kanni, stated twice, once with the Sun's entry & \occ {\scriptsize (1) \textbf{51 days in all}}\occ {\scriptsize (2) \textbf{401 days in all}}\occ {\scriptsize (3) \textbf{159 months in all}}\occ {\scriptsize (4) with the Sun's entry, \textbf{184 days in all}; for the month alone, \textbf{188~months in all}}\occhead \occ (1) 28~Dec~522, 15~Jan~570 \rem{(true Jupiter~only)} \rem{(nearest to Kali 3659)}\occ (2) 4*/5~Jul~552, 22*/23~Jun and 19*/20~Jul~564 \rem{(nearest to Kali 3659)}\occ (3) 555, 566 \rem{(nearest to Kali 3659)}\occ (4) 20~Nov~557, 20~Nov~568 \rem{(true Jupiter~only)} \rem{(nearest to Kali 3659)} & Kali 3659 Makaram 6 ({\scriptsize Daniel~\citeyear{daniel1924}})\newline middle of the 11th c. ({\scriptsize Narayanan~\citeyear{narayanan_perumals}})\newline c. 12th--13th c. ({\scriptsize Raghava Varier~\citeyear{sii43}})\\
\midrule[0.4pt]
38\hypertarget{record-101}{} & \textbf{Kinalur Jaina inscription}\newline{\scriptsize KCAR 128 \textperiodcentered{} SII 34} & Medam; Wednesday; Avittam; Jupiter in Makaram; temple year 189 (starting point not dated; not used) & \occ {\scriptsize \textbf{47 days in all}}\occhead \occ 12 Apr 1083*\occ 17 Apr 1107* & 22 Feb 1083 ({\scriptsize Narayanan~\citeyear{narayanan_perumals}})\newline 17 Apr 1107 ({\scriptsize Aneesh~\citeyear{aneesh2025}})\newline 1083 ({\scriptsize Ramachandran~\citeyear{puthusseri2023}; Raghava Varier~\citeyear{sii43}; Dhiraj~\citeyear{dhiraj2016}})\\
\midrule[0.4pt]
39\hypertarget{record-102}{} & \textbf{Thiru Idakkode temple inscription~1}\newline{\scriptsize KCAR 135} & Vrischikam; Jupiter in Vrischikam & \occ {\scriptsize \textbf{195 months in all}} & beginning of the 10th c. ({\scriptsize Subrahmanya Aiyar~\citeyear{tas3}})\newline 901--1000 ({\scriptsize Mahalingam~\citeyear{mahalingam}})\\
\midrule[0.4pt]
40\hypertarget{record-103}{} & \textbf{Thirukkannankode temple inscription~1}\newline{\scriptsize KCAR 140 \textperiodcentered{} SII 179} & Midhunam; Jupiter in Thulam & \occ {\scriptsize \textbf{180 months in all}} & c. 1001--1100 ({\scriptsize Mahalingam~\citeyear{mahalingam}})\newline c. 17th c. ({\scriptsize Raghava Varier~\citeyear{sii43}})\newline not later than the 11th c. ({\scriptsize Subrahmanya Aiyar~\citeyear{tas3}})\\
\midrule[0.4pt]
41\hypertarget{record-104}{} & \textbf{Thirukkannankode temple inscription~2}\newline{\scriptsize KCAR 141 \textperiodcentered{} SII 180} & Vrischikam; Jupiter in Edavam & \occ {\scriptsize \textbf{137 months in all}} & 901--1000 ({\scriptsize Mahalingam~\citeyear{mahalingam}; Subrahmanya Aiyar~\citeyear{tas3}})\newline c. 17th c. ({\scriptsize Raghava Varier~\citeyear{sii43}})\\
\midrule[0.4pt]
42\hypertarget{record-129}{} & \textbf{Sivagiri temple inscription}\newline{\scriptsize KCAR 142 \textperiodcentered{} SII 158} & Medam; Jupiter in Kanni & \occ {\scriptsize \textbf{149 months in all}} & c. 14th c. ({\scriptsize Raghava Varier~\citeyear{sii43}})\\
\midrule[0.4pt]
43\hypertarget{record-105}{} & \textbf{Sasthamkulangara temple inscription}\newline{\scriptsize KCAR 143 \textperiodcentered{} SII 155} & Medam; Jupiter in Karkidakam & \occ {\scriptsize \textbf{155 months in all}} & c. 1301--1400 ({\scriptsize Subrahmanya Aiyar~\citeyear{tas4}})\newline c. 13th c. ({\scriptsize Raghava Varier~\citeyear{sii43}})\\
\midrule[0.4pt]
44\hypertarget{record-106}{} & \textbf{Kantiyur temple inscription}\newline{\scriptsize KCAR 154 \textperiodcentered{} SII 125} & Thulam; Jupiter in Kanni; temple year 123 (not used) & \occ {\scriptsize \textbf{189 months in all}}\occhead \occ 937, 948 \rem{(nearest to 946, 947)}\occ 949 & Kollam 125 Thulam ({\scriptsize Elamkulam~\citeyear{elamkulam}})\newline 946 ({\scriptsize Gopinatha Rao~\citeyear{tas1}; Daniel~\citeyear{daniel1924}; Rangacharya~\citeyear{rangacharya1919c}})\newline 947 ({\scriptsize Ramachandran~\citeyear{puthusseri2023}})\newline c. 12th c. ({\scriptsize Raghava Varier~\citeyear{sii43}})\\
\midrule[0.4pt]
45\hypertarget{record-107}{} & \textbf{Haripad inscription}\newline{\scriptsize KCAR 156 \textperiodcentered{} SII 127} & Thulam; Jupiter in Chingam & \occ {\scriptsize \textbf{202 months in all}} & c. 13th--14th c. ({\scriptsize Raghava Varier~\citeyear{sii43}})\\
\midrule[0.4pt]
46\hypertarget{record-108}{} & \textbf{Kumaranallur temple inscription}\newline{\scriptsize KCAR 159 \textperiodcentered{} SII 131} & Jupiter in Kanni & \occ {\scriptsize \textbf{128 stays of Jupiter in the sign}} & c. 1001--1100 ({\scriptsize Narayanan~\citeyear{narayanan_perumals}})\newline c. 13th c. ({\scriptsize Raghava Varier~\citeyear{sii43}})\newline not earlier than the middle of the 13th c. ({\scriptsize Subrahmanya Aiyar~\citeyear{tas3}})\\
\midrule[0.4pt]
47\hypertarget{record-109}{} & \textbf{Thrikkakkara temple inscription~13}\newline{\scriptsize KCAR 161 \textperiodcentered{} SII 108} & Kumbham; Jupiter in Chingam & \occ {\scriptsize \textbf{149 months in all}}\occhead \occ 948, 960 \rem{(nearest to 950)} & c. 950 ({\scriptsize Narayanan~\citeyear{narayanan_perumals}})\newline c. 12th c. ({\scriptsize Raghava Varier~\citeyear{sii43}})\\
\midrule[0.4pt]
48\hypertarget{record-110}{} & \textbf{Thrikkakkara temple inscription~14}\newline{\scriptsize KCAR 162 \textperiodcentered{} SII 109} & Kanni; Jupiter in Midhunam\tmark{21} & \occ {\scriptsize \textbf{196 months in all}}\occhead \occ 957\occ 957, 969 \rem{(nearest to 958)}\occ 981 & 981 or 957 ({\scriptsize Subrahmanya Aiyar~\citeyear{tas3}})\newline 958 ({\scriptsize Narayanan~\citeyear{narayanan_perumals}})\newline c. 11th--12th c. ({\scriptsize Raghava Varier~\citeyear{sii43}})\\
\midrule[0.4pt]
49\hypertarget{record-111}{} & \textbf{Thrikkakkara temple inscription~15}\newline{\scriptsize KCAR 163 \textperiodcentered{} SII 110} & Chingam; Jupiter in Kanni & \occ {\scriptsize \textbf{191 months in all}}\occhead \occ 961\occ 972, 973\occ 1044, 1055 \rem{(nearest to 1050)} & 961 ({\scriptsize Narayanan~\citeyear{narayanan_perumals}})\newline 1050 ({\scriptsize Raghava Varier~\citeyear{sii43}})\newline may be 972--973 ({\scriptsize Subrahmanya Aiyar~\citeyear{tas3}})\\
\midrule[0.4pt]
50\hypertarget{record-112}{} & \textbf{Thrikkakkara temple inscription~16}\newline{\scriptsize KCAR 164 \textperiodcentered{} SII 111} & Kanni; Jupiter in Thulam & \occ {\scriptsize \textbf{191 months in all}} & c. 1001--1100 ({\scriptsize Narayanan~\citeyear{narayanan_perumals}})\newline 1201--1300 ({\scriptsize Subrahmanya Aiyar~\citeyear{tas3}})\newline c. 12th--13th c. ({\scriptsize Raghava Varier~\citeyear{sii43}})\\
\midrule[0.4pt]
51\hypertarget{record-113}{} & \textbf{Thrikkakkara temple inscription~17}\newline{\scriptsize KCAR 165 \textperiodcentered{} SII 112} & Chingam; Jupiter in Midhunam & \occ {\scriptsize \textbf{204 months in all}}\occhead \occ 1064, 1076 \rem{(nearest to 1065)} & c. 1065? ({\scriptsize Narayanan~\citeyear{narayanan_perumals}})\newline ``c.-12th century CE'' ({\scriptsize Raghava Varier~\citeyear{sii43}})\\
\midrule[0.4pt]
52\hypertarget{record-114}{} & \textbf{Thrikkulasekharapuram Vishnu temple inscription~1}\newline{\scriptsize KCAR 166 \textperiodcentered{} SII 90} & Makaram; Uthram; temple year 195 (starting point not dated; not used) & \occ {\scriptsize \textbf{3,332 days in all}}\occhead \occ 8*/9~Jan~1075\occ 29*/30~Dec~1075 & c. 1075 ({\scriptsize Narayanan~\citeyear{narayanan_perumals}})\newline c. 1001--1100 ({\scriptsize Ramanatha Ayyar~\citeyear{tas6}})\newline c. 10th--11th c. ({\scriptsize Raghava Varier~\citeyear{sii43}})\\
\midrule[0.4pt]
53\hypertarget{record-115}{} & \textbf{Thrikkulasekharapuram Vishnu temple inscription~2}\newline{\scriptsize KCAR 167 \textperiodcentered{} SII 91} & Thulam; Thiruvonam; Jupiter in Edavam\tmark{21} & \occ {\scriptsize \textbf{332 days in all}} & end of the 12th c. ({\scriptsize Ramanatha Ayyar~\citeyear{tas6}})\newline c. 1001--1100 ({\scriptsize Narayanan~\citeyear{narayanan_perumals}})\newline c. 11th--12th c. ({\scriptsize Raghava Varier~\citeyear{sii43}})\\
\midrule[0.4pt]
54\hypertarget{record-116}{} & \textbf{Parampan Tali stone inscription~2}\newline{\scriptsize KCAR 172 \textperiodcentered{} SII 76} & Midhunam; Jupiter in Medam & \occ {\scriptsize \textbf{183 months in all}} & c. 1001--1100 ({\scriptsize Narayanan~\citeyear{narayanan_perumals}})\newline c. 11th--12th c. ({\scriptsize Raghava Varier~\citeyear{sii43}})\\
\midrule[0.4pt]
55\hypertarget{record-117}{} & \textbf{Thrissur Vatakkunnathan temple inscription~1}\newline{\scriptsize KCAR 174 \textperiodcentered{} SII 79} & Jupiter in Makaram & \occ {\scriptsize \textbf{129 stays of Jupiter in the sign}} & c. 1101--1200 ({\scriptsize Ramanatha Ayyar~\citeyear{tas6}})\newline c. 11th--12th c. ({\scriptsize Raghava Varier~\citeyear{sii43}})\\
\midrule[0.4pt]
56\hypertarget{record-118}{} & \textbf{Thrissur Vatakkunnathan temple inscription~2}\newline{\scriptsize KCAR 175 \textperiodcentered{} SII 80} & Karkidakam; Jupiter in Karkidakam & \occ {\scriptsize \textbf{190 months in all}} & c. 1101--1200 ({\scriptsize Ramanatha Ayyar~\citeyear{tas6}})\newline c. 12th--13th c. ({\scriptsize Raghava Varier~\citeyear{sii43}})\\
\midrule[0.4pt]
57\hypertarget{record-119}{} & \textbf{Thirunelli copper plate~3}\newline{\scriptsize KCAR 187} & Medam; Jupiter in Edavam & \occ {\scriptsize \textbf{166 months in all}}\occ {\scriptsize no published date} & --\\
\midrule[0.4pt]
58\hypertarget{record-120}{} & \textbf{Thirunelli copper plate~4}\newline{\scriptsize KCAR 188} & Kumbham; Jupiter in Makaram & \occ {\scriptsize \textbf{172 months in all}}\occ {\scriptsize no published date} & --\\
\midrule[0.4pt]
59\hypertarget{record-121}{} & \textbf{Maniyur Subrahmanya temple inscription~1}\newline{\scriptsize KCAR 191 \textperiodcentered{} SII 11} & Karkidakam; Jupiter in Edavam & \occ {\scriptsize \textbf{197 months in all}} & c. 1001--1100 ({\scriptsize Narayanan~\citeyear{narayanan_perumals}})\newline 12th c. ({\scriptsize Sarkar~\citeyear{sarkar1973}})\newline c. 11th--12th c. ({\scriptsize Raghava Varier~\citeyear{sii43}})\\
\midrule[0.4pt]
60\hypertarget{record-122}{} & \textbf{Pullur Kotavalam temple inscription}\newline{\scriptsize KCAR 195 \textperiodcentered{} SII 2} & Jupiter in Karkidakam (same statement as KCAR 49) & \occ {\scriptsize \textbf{129 stays of Jupiter in the sign}}\occhead \occ 1017--18, 1029--30 \rem{(nearest to 1020)} & 1020 ({\scriptsize Raghava Varier~\citeyear{sii43}; Narayanan, in Rajesh~\citeyear{rajesh2022}})\\
\midrule[0.4pt]
61\hypertarget{record-123}{} & \textbf{Suchindram inscription}\newline{\scriptsize KCAR 203} & Kanni 30; Tuesday; Pooruruttathi\tmark{22} & \occ {\scriptsize \textbf{20 days in all} with Kanni~30}\occhead \occ 25~Sep~988* \rem{(following-day rule only)} and\newline 26~Sep~1083 \rem{(nearest to 999)} & 29 Aug 999 ({\scriptsize Mahalingam~\citeyear{mahalingam}; Sewell~\citeyear{sewell1932}; Kielhorn~\citeyear{kielhorn1898}})\newline 999 ({\scriptsize Varghese~\citeyear{varghese2015}})\\
\midrule[0.4pt]
62\hypertarget{record-124}{} & \textbf{Taliparamba copper plate}\newline{\scriptsize SII 7} & (1) Kanni; Jupiter in Medam\newline (2) Midhunam; Jupiter in Karkidakam & \occ {\scriptsize (1) \textbf{147 months in all}}\occ {\scriptsize (2) \textbf{182 months in all}} & c. 12th--13th c. ({\scriptsize Raghava Varier~\citeyear{sii43}})\\
\midrule[0.4pt]
63\hypertarget{record-125}{} & \textbf{Mariyamman kovil inscription, Sulthan Batteri}\newline{\scriptsize SII 23} & Chingam; Jupiter in Makaram & \occ {\scriptsize \textbf{171 months in all}} & c. 13th c. ({\scriptsize Raghava Varier~\citeyear{sii43}})\\
\midrule[0.4pt]
64\hypertarget{record-127}{} & \textbf{Angatippuram inscription}\newline{\scriptsize SII 62} & Jupiter in Midhunam & \occ {\scriptsize \textbf{129 stays of Jupiter in the sign}} & c. 12th--13th c. ({\scriptsize Raghava Varier~\citeyear{sii43}})\\
\midrule[0.4pt]
65\hypertarget{record-128}{} & \textbf{Koratti inscription}\newline{\scriptsize SII 124} & (1) Makaram; Jupiter in Kanni\newline (2) Thulam, day partly lost; Jupiter in Kumbham & \occ {\scriptsize (1) \textbf{180 months in all}}\occ {\scriptsize (2) \textbf{178 months in all}} & c. 12th--13th c. ({\scriptsize Raghava Varier~\citeyear{sii43}})\\
\end{longtable}
\enlargethispage{20pt}\par\smallskip{\scriptsize\setlength{\parskip}{2.5pt plus .5pt}\textbf{Notes to Table 8}\par\nopagebreak \tnote{19}\,KCAR 25: Subrahmanya Aiyar gives 1004 CE only if the regnal year is emended. KCAR 99: Elamkulam gives the date conditionally. \par \tnote{20}\,KCAR 52: KCAR takes the deity's year as Kali 3706 (604--605 CE), but Jupiter is not in Medam in Kanni of those years. \par \tnote{21}\,KCAR 64: ``n\={a}lu'' (four) belongs with the next word, the Four Ta\d{l}is, as in the book's own rendering, so it is not a day of the month. KCAR 162, 167: SII's summaries put Jupiter in Kanni and in Thulam, but its own texts, like KCAR, name these as the months. \par \tnote{22}\,KCAR 203: TAS II prints Kanni 30. Kielhorn~(\citeyear{kielhorn1898}) translated ``three evenings having expired'' and adopted Kanni 3. With Kanni 3, our computation likewise gives 29 August 999. \par \emph{Counting the occasions.} An occasion is one day, one month or one stay of Jupiter in a sign. A stay counts once even if Jupiter, moving backward, leaves the sign and returns to it within a few months. Months are counted under the default month rule and days under either rule, and the days allowed by mean and by true Jupiter are counted together. A published span of years is taken as one interval, and a published Kollam or Kali year as its two CE years, or as one where the author also gives the month; the Kali year for KCAR 120 is read as years elapsed. The nearest occasion is chosen by year. Where only one month rule, or only the mean or the true Jupiter, gives a day, this is marked; days joined by a slash may come from different month rules. A century or a reign adds no occasion. A search of the Kerala Historical Ephemeris \citep{mathew2026khe} for the elements in the table gives the days of every occasion; the lunar month of KCAR 77 is calculated as in note~8 to Table 4.\par}

\Needspace{22\baselineskip}
\subsubsection{No match}\label{no-match}
{\small In the four entries of Table 9, no day in the stated Kollam year or years carries every element as read (Section 4.1).\par}\medskip
\hypertarget{table-9}{}
\begin{longtable}{@{}L{0.03\linewidth}L{0.18\linewidth}L{0.20\linewidth}L{0.17\linewidth}L{0.36\linewidth}@{}}
\multicolumn{5}{@{}l}{\textbf{Table 9. Records with no match} (4 entries)}\\*[3pt]
\toprule Sl. & Record & Elements as read & Computed result & Published dates\\*\midrule
\endfirsthead
\multicolumn{5}{@{}l}{\textbf{Table 9. Records with no match} (4 entries) (continued)}\\*[3pt]
\toprule Sl. & Record & Elements as read & Computed result & Published dates\\*\midrule
\endhead
\multicolumn{5}{@{}r}{\scriptsize continued}\\\endfoot
\bottomrule\endlastfoot
1\hypertarget{record-59}{} & \textbf{Kilimannur copper plates}\newline{\scriptsize KCAR 96 \textperiodcentered{} SII 159} & Kollam 343; Medam 12/13; Thursday; Thrayodashi (tithi 13, half not stated); Uthram; Jupiter in Makaram & no day in Kollam 343 & 4 Apr 1168 ({\scriptsize TAS V, ed. Ramanatha Ayyar~\citeyear{tas5}})\newline 1168 ({\scriptsize Ramachandran~\citeyear{puthusseri2023}; Narayanan~\citeyear{narayanan_perumals}; Raghava Varier~\citeyear{sii43}})\newline 1169 ({\scriptsize Veluthat~\citeyear{veluthat}})\\
\midrule[0.4pt]
2\hypertarget{record-39}{} & \textbf{Tiruvattar temple inscription}\newline{\scriptsize KCAR 97 \textperiodcentered{} SII 168} & Kollam 348; Meenam 10/11; Thursday; Anizham; Jupiter in Karkidakam & no day in Kollam 348 & 16 Mar 1172 ({\scriptsize Kielhorn~\citeyear{kielhorn1903}})\newline 22 Feb, 1 Mar, 8 Mar or 15 Mar 1173 ({\scriptsize Schram~\citeyear{schram1896}})\newline 8 Mar 1173 ({\scriptsize Swamikannu Pillai, in Subrahmanya Aiyar~\citeyear{tas4}})\newline 4 Mar 1223 ({\scriptsize Mahalingam~\citeyear{mahalingam}})\newline c. Mar 1173 ({\scriptsize Sundaram Pillai~\citeyear{sundarampillai1895}})\newline 1173 ({\scriptsize Ramachandran~\citeyear{puthusseri2023}; Raghava Varier~\citeyear{sii43}})\newline 1174 ({\scriptsize TAS VII, ed. Ramanatha Ayyar~\citeyear{tas7}})\newline Kollam 388 ({\scriptsize Gopinatha Rao, in Subrahmanya Aiyar~\citeyear{tas3}})\newline Kollam 398; also Gopinatha Rao's Kollam 398 ({\scriptsize Velu Pillai~\citeyear{velupillai1940}})\\
\midrule[0.4pt]
3\hypertarget{record-40}{} & \textbf{Killiyur temple inscription}\newline{\scriptsize KCAR 98} & Kollam 354; Vrischikam; Thursday; Moolam & no day in Kollam 354 & 3 Nov 1179 ({\scriptsize Mahalingam~\citeyear{mahalingam}})\newline Kollam 354 Vrischikam 8 ({\scriptsize Elamkulam~\citeyear{elamkulam}})\newline 1178 ({\scriptsize Ramachandran~\citeyear{puthusseri2023}})\\
\midrule[0.4pt]
4\hypertarget{record-41}{} & \textbf{Thazhakudi Amman story}\newline{\scriptsize KCAR 114} & Kollam 442/443; Chingam 11; Friday & no day in Kollam 442 or 443 & 1266 ({\scriptsize Ramachandran~\citeyear{puthusseri2023}})\\
\end{longtable}

\end{landscape}
\hypersetup{pdfview=XYZ}
\restoregeometry

\hypertarget{agreement-between-methods}{\subsection{Comparison with the \={A}ryabha\d{t}\={\i}ya and S\={u}rya-siddh\={a}nta methods}\label{agreement-between-methods}}

To see whether the choice of method changes the dates, we dated 23 entries again with two other traditional methods, the \={A}ryabha\d{t}\={\i}ya and the S\={u}rya-siddh\={a}nta. These are the 19 entries in Table 4 that are dated to one day or neighbouring days, and 4 in Table 5 that have two to four possible days (KCAR 32, 41 and 133, and SII 31). With the \={A}ryabha\d{t}\={\i}ya, 20 of the 23 entries have the same days as with Parahita; the other 3 are KCAR 32, 41 and 150. With the S\={u}rya-siddh\={a}nta, 19 have the same days; the other 4 are KCAR 32, 41, 133 and 151. Both methods add 17 March 1415 CE for KCAR 32. With the S\={u}rya-siddh\={a}nta, this day is a borderline case, because a nak\d{s}atra ends within minutes of sunrise. For KCAR 41, 1~March 1116~CE is also a borderline case, because with Parahita, Uthram ends about two minutes after sunrise.

\hypertarget{discussion}{\section{Discussion}\label{discussion}}

\hypertarget{what-the-astronomy-can-and-cannot-give}{\subsection{What the astronomy can and cannot establish}\label{what-the-astronomy-can-and-cannot-give}}

The calculation shows on which days the elements of a record, as read and as tested, hold under the astronomy of Kerala. It cannot show on which of those days the record was written, nor whether its elements were written and read correctly.

\textbf{Agreement is not confirmation.} Many of the published dates were themselves computed from the elements of the records (Section 2.4), so agreement with them is not independent evidence. The astronomical evidence should be assessed together with the palaeographic, linguistic and historical evidence, such as the script, the language, and the persons and events that a record names.

\textbf{Differences of convention or of reading.} A date can shift by a day with the rule used for the first day of the month (Section 2.2). For KCAR 35, day 20 of Vrischikam is 15 November 1011 CE under our default rule, but 14 November, the published day, under the sunset rule. A different reading of one digit can move a date by decades. The first Thiruvallam temple inscription (KCAR 109) is an example. Sundaram Pillai~(\citeyear{sundarampillai1895}) read its year as Kollam 319 (1144 CE), and several later authors repeat that reading. Subrahmanya Aiyar~(\citeyear{tas3}) read it as Kollam 399 (1224 CE). The record places Jupiter in Vrischikam in the month Makaram. Elamkulam~(\citeyear{elamkulam}) showed that this is true in 399 but not in 319, and our calculation confirms it.

\textbf{Published years of the recurring records.} Of the 44 entries of Table 8 with a published year or span to compare, 29 have at least one published year or span that contains no matching occasion. In 15 of these 29, none of the published years or spans contains a matching occasion. Both counts include approximate years and differences of a single year. Records whose published years do not match deserve further study.

\textbf{Records with no match.} For the four records in Table 9, and for one date in the Navaykkulam inscription (KCAR 150, Table 4), no day in the stated Kollam year has all the stated elements. The Kilimannur copper plates (KCAR 96) state that Jupiter is in Makaram, but Jupiter is not in Makaram at any time in Kollam 343. The Tiruvattar inscription (KCAR 97) states a Thursday with Anizham, but Anizham does not fall on a Thursday in Meenam of Kollam 348. Kielhorn~(\citeyear{kielhorn1903}) used a translation in which the day of the month is left blank. His date, 16 March 1172 CE, is a Thursday with Anizham, but it is day 23 of Meenam in Kollam 347. The Killiyur inscription (KCAR 98) states a Thursday with Moolam, but Moolam does not fall on a Thursday in Vrischikam of Kollam 354. The Thazhakudi Amman story (KCAR 114) states that Chingam 11 is a Friday, but it does not fall on a Friday in Kollam 442 or 443. The Navaykkulam inscription states that Edavam 20 is a Monday, but it is a Friday in Kollam 613 and a Saturday or a Sunday in Kollam 614, depending on the month rule.

\hypertarget{four-records}{\subsection{A closer look at four records}\label{four-records}}

\textbf{KCAR 10, Netumpuram Tali temple inscription 1.} KCAR reads the year as Kali 4030, and the record places Jupiter in Midhunam, but Jupiter was not in Midhunam in that year. Scholars also disagree on whether the number at the end of the record is complete: Narayanan~(\citeyear{narayanan_perumals}) reads 4000, and Elamkulam~(\citeyear{elamkulam}) argues for 4035. Jupiter was in Midhunam for a part of each of these two years. Table 7 therefore dates the Kali year as KCAR reads it and Jupiter's sign separately.

\textbf{KCAR 67, Kollam Rameswaram temple inscription.} The record gives Chingam 9 of Kollam 278 and says that Jupiter had entered Kanni. If the year begins with Chingam, Chingam 9 is 5 August 1102 CE. But Jupiter was also in Chingam then, not yet in Kanni, so the two details do not agree. It entered Kanni only on 20 September by its true place and on 22 December by its mean place. There are two ways to reconcile them. The first is that the year begins with Kanni. Chingam is then the last month of Kollam 278, and Chingam 9 is 5 August 1103 CE, when Jupiter was in Kanni. The second is that the words about Jupiter name only the year, the one in which it entered Kanni, and not its place on that day. Chingam 9 can then still be 5 August 1102 CE, in the year that most authors give. If 9 counts the days elapsed, the day is 6 August in either year (Table 7).

\textbf{KCAR 133, Viraraghava copper plate.} The plate gives no year. Elamkulam~(\citeyear{elamkulam}) dates it to Meenam 21 of Kollam 400, which is 15 March 1225 CE, and Kielhorn~(\citeyear{kielhorn1900}) to 15 March 1320~CE. In our calculation, both days are Meenam 21 by the default rule, and both are Saturdays with Rohini, as the plate says, but Jupiter was still in Dhanu on both days, while the plate places it in Makaram. Elamkulam also found that Jupiter had not yet reached Makaram on either day, but he accepted the difference of a few degrees and chose 1225 CE on the basis of linguistic and historical evidence. Kielhorn, using the \={A}rya-siddh\={a}nta, found Jupiter just inside Makaram in 1320 CE. By our calculation, all the plate's elements hold on the same day only in 680, 775 and 1854 CE, within the period 500--2025 CE (Table 5).

\textbf{KCAR 155, Kantiyur inscription 3.} The record gives its day as a count of days in the Kali era, written as a word (\emph{hem\={a}tm\={a} sausum\={a}nya\d{h}}). We read the word as 1,577,558, as K. P. Padmanabha Menon had done earlier (TAS~I; \citealp{tas1}). This is 1 or 2 April 1218 CE, depending on how the days are counted. Both days are in Medam with Jupiter in Edavam, as the record says, but the tithi does not agree: the second tithi of the bright half, as KCAR gives it, fell on 29--30 March. Leaving out the tithi alone gives the two days in Table 7 (Sl.~12, row b). For the completion of the repairs to the same temple, recorded in KCAR 108, we get 1 April 1218 CE (Table 4), which is one of these two days.

\hypertarget{the-beginning-of-the-kollam-era}{\subsection{The beginning of the Kollam era}\label{the-beginning-of-the-kollam-era}}

Many of the records are dated in the Kollam era, but the sources do not agree on its first day. We examined four published days: 25 July and 25 August, in 824 and in 825 CE (Table 10). The four days can be attributed to differences in two conventions: how the years are counted and which month begins the year.

\textbf{How the years are counted.} The years of an era can be counted in two ways. Like a person's age, the count can start from zero, so that year 1 comes only after one full year has passed. Or, like the first century, the very first year can be called year 1. If the Kollam era is counted from zero, it began in 824 CE; if its first year is year 1, it began in 825 CE. The two counts differ only in whether a year 0 (824--825 CE) comes before year 1. The year numbered 1 begins in 825 CE in both \citep[p.~45]{sewelldikshit1896}, so the Kollam years in the records are the same under either.

\textbf{The first month of the year.} \citet[p.~45]{sewelldikshit1896} record that in their time, the year began with Chingam in South Malabar and with Kanni in North Malabar. We computed the first days of both months in 824 and 825 CE with Parahita, the \={A}ryabha\d{t}\={\i}ya and the S\={u}rya-siddh\={a}nta, for Thrissur, Kozhikode and Thiruvananthapuram, under the three month rules of Section 2.2. The result is the same in every case: in both years, Chingam begins on 25 July and Kanni on 25 August.

Each of the four days is therefore the first day of the era under its own convention. The sources in Table~10 do not agree on the convention, and our calculation cannot show which one was followed when the era began.

\par\Needspace{30\baselineskip}\noindent\begin{minipage}{\linewidth}
\textbf{Table 10.} Four published dates for the first day of the Kollam era. Each day is the first civil day of the first month in our computation. Kali day: days elapsed from the start of the Kali age.\par\medskip
{\footnotesize\setlength{\tabcolsep}{2.5pt}\renewcommand{\arraystretch}{1.1}
\begin{tabular*}{\linewidth}{@{\extracolsep{\fill}}L{66pt}L{44pt}L{36pt}L{44pt}L{106pt}L{132pt}@{}}
\toprule
\multicolumn{4}{@{}c}{\textbf{Our computation}} & \multicolumn{2}{c@{}}{\textbf{Published works giving the same day}}\\
\cmidrule(r){1-4}\cmidrule(l){5-6}
First day (Julian) & First month & First year & Kali day & Source & Basis given\\\midrule
Mon 25 Jul 824 & Chingam & 0 & 1,433,764 & Gisl\'{e}n (\citeyear{gislen2018}) & Computed Sun's entry into Si\d{m}ha (S\={u}rya-siddh\={a}nta); 824 as year 0; corrects Sarma by one month\\\midrule
Thu 25 Aug 824 & Kanni & 0 & 1,433,795 & Sarma (\citeyear{sarma1996}) & Stated in his opening section, apparently as Chingam 1\\\addlinespace[2pt]
 & & & & Bag (\citeyear{bag2003}) & Chronogram, 1,434,160 days, p.~29; by our computation this count is 25 Aug 825\\\midrule
Tue 25 Jul 825 & Chingam & 1 & 1,434,129 & Swamikannu Pillai (\citeyear{swamikannu1922}) & Computed tables, South Malabar\\\addlinespace[2pt]
 & & & & Elamkulam (\citeyear{elamkulam}) & Southern tradition\\\midrule
Fri 25 Aug 825 & Kanni & 1 & 1,434,160$^{*}$ & Burgess, in Cunningham (\citeyear{cunningham1883}) & No basis given\\\addlinespace[2pt]
 & & & & Logan (\citeyear{logan1887}) & Chronogram \emph{\={a}c\={a}rya-v\={a}g-abhedy\={a}}, 1,434,160 days\\\addlinespace[2pt]
 & & & & Sewell, in Schram (\citeyear{schram1896}) & 1,434,160 days elapsed; Schram gives Julian day 2,022,626\\\addlinespace[2pt]
 & & & & Sarma (\citeyear{sarma1996}) & Stated in his conclusion\\\addlinespace[2pt]
 & & & & Bag (\citeyear{bag2003}) & Example 2, from 1,434,160 days\\\addlinespace[2pt]
 & & & & Swamikannu Pillai (\citeyear{swamikannu1922}) & Computed tables, North Malabar\\\addlinespace[2pt]
 & & & & Elamkulam (\citeyear{elamkulam}) & Malabar practice\\
\bottomrule
\end{tabular*}\par\smallskip
$^{*}$Also given by Logan, Sewell and Bag.\par}
\end{minipage}\par\medskip

\textbf{What it changes for the records.} The choice between 824 and 825 CE changes no date. The choice of first month matters mainly for dates in Chingam. KCAR 89 (Kollam 302, Chingam) falls in 1126 CE if the year begins with Chingam and in 1127 CE if it begins with Kanni; KCAR 152 is similar, and KCAR 67 is discussed in Section 4.2. For the other records, the choice moves at most the ends of a range.

\hypertarget{limits}{\subsection{Limits}\label{limits}}
\textbf{The sources.} The readings used here are those of the two printed books, not of the stones or plates. Of the 128 entries, 43 are printed in only one of the books, so there is no second reading to compare. In three records, the printed Kollam years conflict (KCAR 104, 144 and 209), and both are shown. For KCAR 95, the two books take the same words as different years. The published dates were compiled and checked by AI models, not by hand, and are given for comparison only.

\textbf{The matching rule.} A day is accepted when each tested element holds at some moment of that day. Since the records do not say at what moment they were written, we cannot show that all the elements held together. Nor do the records say whether the mean or the true place of Jupiter was meant, so we give the days allowed by either.

\textbf{The calculation.} All the calculations, including those in the Kerala Historical Ephemeris, are done with our Python library jyotirganita, so the agreement between the methods does not exclude a shared error.

\hypertarget{conclusion}{\section{Conclusion}\label{conclusion}}

We dated historical records of Kerala from their era and astronomical details, using the Parahita method. The computations were done with our two open tools, the Python library jyotirganita and the Kerala Historical Ephemeris. We studied 128 entries from \emph{Kerala Charithrathinte Adisthana Rekhakal} and \emph{South Indian Inscriptions}, vol.~XLIII, and compared our results with the published dates. Of these entries, 28 have a single result and 6 have several results. Eight entries are dated only by converting their era year or Kali day. For 16 entries, the result depends on how the text is read, 4 have no match, and 1 is not yet decoded. The largest group, 65 entries, states no usable era year. The elements of these entries recur many times over the centuries, so astronomy alone cannot determine a single date. But it can be used to test a date proposed from other evidence.

We also studied the beginning of the Kollam era. The four published dates for its first day can be attributed to differences in two conventions: whether the era begins with year 0, in 824 CE, or with year 1, in 825 CE, and whether the year begins with Chingam or Kanni. The calculation cannot show which convention was followed when the era began.

To our knowledge, this is the first systematic study of these records using the Parahita method. The results use only the era and the astronomical details of each record, and should be assessed together with palaeographic, linguistic and historical evidence. As the library and the ephemeris are openly available, the results can be reproduced and revised as readings improve or new records are published. The results and the tools can be used further in reconstructing the reigns of the C\={e}ra kings of Mahodayapuram and of the later rulers of southern Kerala.

\hypertarget{data-and-statements}{\section*{Statements and Declarations}\label{data-and-statements}}
\addcontentsline{toc}{section}{Statements and Declarations}

\textbf{Data availability.} All computations use jyotirganita 1.0.0 (Python Package Index; Zenodo, \doiurl{10.5281/zenodo.23861572}) and the Kerala Historical Ephemeris, 500--2025 CE, version 1.1.0 (Zenodo, \doiurl{10.5281/zenodo.24644053}; \href{https://github.com/thomas-mathew-lab/kerala-historical-ephemeris}{\mbox{https://github.com/}\hspace{0pt plus 1fil}\allowbreak\mbox{thomas-mathew-lab/kerala-historical-ephemeris}}). The list of sources for the published dates is available from the corresponding author on request.

\textbf{Use of AI tools.} AI assistants, Claude Opus 5.5 and 5.6 (Anthropic) and GPT-6.2 and 6.3 Astra (OpenAI), were used to compile the elements of the records, run the computations with jyotirganita, compile and check the published dates, and draft and review the text; the authors take full responsibility for the paper. The software was also developed with AI assistance. No AI tool is an author; the authors designed the study and set its rules.

\textbf{CRediT authorship contribution statement.} \textbf{Thomas Mathew:} Conceptualization, Methodology, Software, Investigation, Formal analysis, Data curation, Writing -- original draft, Writing -- review \& editing, Supervision. \textbf{Byju Mathew:} Conceptualization, Validation, Resources. \textbf{Sivaranjan K.~H.:} Investigation, Validation, Resources. \textbf{Ananthu S.:} Investigation, Validation, Resources.

\textbf{Funding.} This work received no funding.

\textbf{Competing interests.} None.

\hypertarget{references}{\section*{References}\label{references}}
\addcontentsline{toc}{section}{References}

\begingroup\renewcommand{\bibsection}{}\endgroup

\newpage
\hypertarget{index-of-records}{\section*{Appendix: index of records}\label{index-of-records}}
\addcontentsline{toc}{section}{Appendix: index of records}

{\scriptsize For each KCAR and SII XLIII number, the table and serial number of its row (Table:Sl.).\par
\begin{multicols}{6}\raggedcolumns\setlength{\parskip}{0pt}\noindent\textbf{KCAR}\par
10~(\hyperlink{record-56}{7:1})\par
11~(\hyperlink{record-64}{8:1})\par
19~(\hyperlink{record-65}{8:2})\par
20~(\hyperlink{record-66}{8:3})\par
21~(\hyperlink{record-67}{8:4})\par
22~(\hyperlink{record-68}{8:5})\par
23~(\hyperlink{record-69}{8:6})\par
25~(\hyperlink{record-70}{8:7})\par
27~(\hyperlink{record-71}{8:8})\par
28~(\hyperlink{record-72}{8:9})\par
29~(\hyperlink{record-73}{8:10})\par
32~(\hyperlink{record-32}{5:1})\par
35~(\hyperlink{record-74}{8:11})\par
36~(\hyperlink{record-75}{8:12})\par
37~(\hyperlink{record-76}{8:13})\par
40~(\hyperlink{record-77}{8:14})\par
41~(\hyperlink{record-33}{5:2})\par
42~(\hyperlink{record-78}{8:15})\par
43~(\hyperlink{record-79}{8:16})\par
44~(\hyperlink{record-80}{8:17})\par
47~(\hyperlink{record-81}{8:18})\par
49~(\hyperlink{record-82}{8:19})\par
50~(\hyperlink{record-83}{8:20})\par
51~(\hyperlink{record-84}{8:21})\par
52~(\hyperlink{record-85}{8:22})\par
58~(\hyperlink{record-86}{8:23})\par
60~(\hyperlink{record-87}{8:24})\par
61~(\hyperlink{record-88}{8:25})\par
62~(\hyperlink{record-89}{8:26})\par
63~(\hyperlink{record-90}{8:27})\par
64~(\hyperlink{record-91}{8:28})\par
65~(\hyperlink{record-92}{8:29})\par
66~(\hyperlink{record-93}{8:30})\par
67~(\hyperlink{record-58}{7:2})\par
71~(\hyperlink{record-94}{8:31})\par
75~(\hyperlink{record-44}{6:1})\par
77~(\hyperlink{record-95}{8:32})\par
79~(\hyperlink{record-1}{4:1})\par
80~(\hyperlink{record-2}{4:2})\par
87~(\hyperlink{record-3}{4:3})\par
88~(\hyperlink{record-4}{4:4})\par
89~(\hyperlink{record-5}{5:3})\par
90~(\hyperlink{record-6}{4:5})\par
91~(\hyperlink{record-45}{6:2})\par
92~(\hyperlink{record-7}{4:6})\par
93~(\hyperlink{record-8}{4:7})\par
94~(\hyperlink{record-96}{8:33})\par
95~(\hyperlink{record-9}{7:3})\par
96~(\hyperlink{record-59}{9:1})\par
97~(\hyperlink{record-39}{9:2})\par
98~(\hyperlink{record-40}{9:3})\par
99~(\hyperlink{record-97}{8:34})\par
100~(\hyperlink{record-10}{4:8})\par
101~(\hyperlink{record-98}{8:35})\par
102~(\hyperlink{record-11}{4:9})\par
104~(\hyperlink{record-60}{7:4})\par
105~(\hyperlink{record-99}{8:36})\par
106~(\hyperlink{record-12}{4:10})\par
107~(\hyperlink{record-34}{7:5})\par
108~(\hyperlink{record-13}{4:11})\par
109~(\hyperlink{record-14}{4:12})\par
110~(\hyperlink{record-15}{4:13})\par
111~(\hyperlink{record-16}{4:14})\par
112~(\hyperlink{record-17}{4:15})\par
113~(\hyperlink{record-18}{4:16})\par
114~(\hyperlink{record-41}{9:4})\par
115~(\hyperlink{record-19}{4:17})\par
117~(\hyperlink{record-35}{7:6})\par
118~(\hyperlink{record-36}{7:7})\par
119~(\hyperlink{record-46}{4:18})\par
120~(\hyperlink{record-100}{8:37})\par
128~(\hyperlink{record-101}{8:38})\par
129~(\hyperlink{record-37}{7:8})\par
133~(\hyperlink{record-61}{5:4})\par
134~(\hyperlink{record-47}{6:3})\par
135~(\hyperlink{record-102}{8:39})\par
140~(\hyperlink{record-103}{8:40})\par
141~(\hyperlink{record-104}{8:41})\par
142~(\hyperlink{record-129}{8:42})\par
143~(\hyperlink{record-105}{8:43})\par
144~(\hyperlink{record-48}{7:9})\par
145~(\hyperlink{record-42}{7:10})\par
146~(\hyperlink{record-20}{4:19})\par
147~(\hyperlink{record-21}{4:20})\par
148~(\hyperlink{record-22}{4:21})\par
149~(\hyperlink{record-43}{7:11})\par
150~(\hyperlink{record-23}{4:22})\par
151~(\hyperlink{record-62}{4:23})\par
152~(\hyperlink{record-24}{5:5})\par
153a~(\hyperlink{record-49}{6:4})\par
153b~(\hyperlink{record-50}{6:5})\par
154~(\hyperlink{record-106}{8:44})\par
155~(\hyperlink{record-51}{7:12})\par
156~(\hyperlink{record-107}{8:45})\par
157~(\hyperlink{record-25}{7:13})\par
159~(\hyperlink{record-108}{8:46})\par
161~(\hyperlink{record-109}{8:47})\par
162~(\hyperlink{record-110}{8:48})\par
163~(\hyperlink{record-111}{8:49})\par
164~(\hyperlink{record-112}{8:50})\par
165~(\hyperlink{record-113}{8:51})\par
166~(\hyperlink{record-114}{8:52})\par
167~(\hyperlink{record-115}{8:53})\par
172~(\hyperlink{record-116}{8:54})\par
173~(\hyperlink{record-38}{7:14})\par
174~(\hyperlink{record-117}{8:55})\par
175~(\hyperlink{record-118}{8:56})\par
187~(\hyperlink{record-119}{8:57})\par
188~(\hyperlink{record-120}{8:58})\par
191~(\hyperlink{record-121}{8:59})\par
193~(\hyperlink{record-52}{6:6})\par
195~(\hyperlink{record-122}{8:60})\par
203~(\hyperlink{record-123}{8:61})\par
209~(\hyperlink{record-53}{7:15})\par\smallskip
\end{multicols}
\begin{multicols}{6}\raggedcolumns\setlength{\parskip}{0pt}\noindent\textbf{SII XLIII}\par
2~(\hyperlink{record-82}{8:19})\par
2~(\hyperlink{record-122}{8:60})\par
3~(\hyperlink{record-52}{6:6})\par
7~(\hyperlink{record-124}{8:62})\par
11~(\hyperlink{record-121}{8:59})\par
13~(\hyperlink{record-54}{6:7})\par
14~(\hyperlink{record-83}{8:20})\par
16~(\hyperlink{record-66}{8:3})\par
23~(\hyperlink{record-125}{8:63})\par
24~(\hyperlink{record-33}{5:2})\par
25~(\hyperlink{record-78}{8:15})\par
28~(\hyperlink{record-26}{4:24})\par
29~(\hyperlink{record-27}{4:25})\par
31~(\hyperlink{record-28}{5:6})\par
34~(\hyperlink{record-101}{8:38})\par
42~(\hyperlink{record-77}{8:14})\par
44~(\hyperlink{record-29}{4:26})\par
48~(\hyperlink{record-88}{8:25})\par
50~(\hyperlink{record-30}{4:27})\par
51~(\hyperlink{record-55}{6:8})\par
54~(\hyperlink{record-126}{7:16})\par
60~(\hyperlink{record-63}{7:17})\par
62~(\hyperlink{record-127}{8:64})\par
68~(\hyperlink{record-31}{4:28})\par
71~(\hyperlink{record-68}{8:5})\par
72~(\hyperlink{record-72}{8:9})\par
75~(\hyperlink{record-93}{8:30})\par
76~(\hyperlink{record-116}{8:54})\par
77~(\hyperlink{record-87}{8:24})\par
78~(\hyperlink{record-38}{7:14})\par
79~(\hyperlink{record-117}{8:55})\par
80~(\hyperlink{record-118}{8:56})\par
86~(\hyperlink{record-80}{8:17})\par
89~(\hyperlink{record-86}{8:23})\par
90~(\hyperlink{record-114}{8:52})\par
91~(\hyperlink{record-115}{8:53})\par
92~(\hyperlink{record-61}{5:4})\par
95~(\hyperlink{record-90}{8:27})\par
97~(\hyperlink{record-65}{8:2})\par
98~(\hyperlink{record-67}{8:4})\par
99~(\hyperlink{record-69}{8:6})\par
100~(\hyperlink{record-70}{8:7})\par
101~(\hyperlink{record-71}{8:8})\par
102~(\hyperlink{record-74}{8:11})\par
103~(\hyperlink{record-84}{8:21})\par
104~(\hyperlink{record-79}{8:16})\par
105~(\hyperlink{record-75}{8:12})\par
106~(\hyperlink{record-85}{8:22})\par
108~(\hyperlink{record-109}{8:47})\par
109~(\hyperlink{record-110}{8:48})\par
110~(\hyperlink{record-111}{8:49})\par
111~(\hyperlink{record-112}{8:50})\par
112~(\hyperlink{record-113}{8:51})\par
117~(\hyperlink{record-94}{8:31})\par
119~(\hyperlink{record-64}{8:1})\par
124~(\hyperlink{record-128}{8:65})\par
125~(\hyperlink{record-106}{8:44})\par
126~(\hyperlink{record-51}{7:12})\par
127~(\hyperlink{record-107}{8:45})\par
128~(\hyperlink{record-25}{7:13})\par
131~(\hyperlink{record-108}{8:46})\par
132~(\hyperlink{record-32}{5:1})\par
133~(\hyperlink{record-76}{8:13})\par
134~(\hyperlink{record-91}{8:28})\par
135~(\hyperlink{record-2}{4:2})\par
139~(\hyperlink{record-73}{8:10})\par
144~(\hyperlink{record-81}{8:18})\par
145~(\hyperlink{record-89}{8:26})\par
146~(\hyperlink{record-49}{6:4})\par
147~(\hyperlink{record-50}{6:5})\par
148~(\hyperlink{record-100}{8:37})\par
151~(\hyperlink{record-58}{7:2})\par
152~(\hyperlink{record-1}{4:1})\par
153~(\hyperlink{record-22}{4:21})\par
154~(\hyperlink{record-99}{8:36})\par
155~(\hyperlink{record-105}{8:43})\par
156~(\hyperlink{record-19}{4:17})\par
157~(\hyperlink{record-23}{4:22})\par
158~(\hyperlink{record-129}{8:42})\par
159~(\hyperlink{record-59}{9:1})\par
160~(\hyperlink{record-12}{4:10})\par
161~(\hyperlink{record-60}{7:4})\par
162~(\hyperlink{record-46}{4:18})\par
163~(\hyperlink{record-11}{4:9})\par
165~(\hyperlink{record-44}{6:1})\par
166~(\hyperlink{record-42}{7:10})\par
168~(\hyperlink{record-39}{9:2})\par
169~(\hyperlink{record-43}{7:11})\par
170~(\hyperlink{record-53}{7:15})\par
172~(\hyperlink{record-48}{7:9})\par
173~(\hyperlink{record-46}{4:18})\par
174~(\hyperlink{record-8}{4:7})\par
175~(\hyperlink{record-96}{8:33})\par
176~(\hyperlink{record-9}{7:3})\par
177~(\hyperlink{record-10}{4:8})\par
178~(\hyperlink{record-36}{7:7})\par
179~(\hyperlink{record-103}{8:40})\par
180~(\hyperlink{record-104}{8:41})\par
181~(\hyperlink{record-20}{4:19})\par
182~(\hyperlink{record-21}{4:20})\par
\end{multicols}}


\begin{thebibliography}{99}
\bibitem[Aneesh(2018)]{aneesh2018} Aneesh S (2018) Problems in fixing the regnal years of the rulers of Mahodayapuram from ninth century AD to tenth century AD: a historical reappraisal. Heritage: Journal of Multidisciplinary Studies in Archaeology 6:1058--1066. \weburl{heritageuniversityofkerala.com/JournalPDF/Volume6/55.pdf}
\bibitem[Aneesh(2020)]{aneesh2020} Aneesh S (2020) Kurum\={a}tt\={u}r inscription of the C\={e}ra king R\={a}ma R\={a}ja\'{s}\={e}khara. Heritage: Journal of Multidisciplinary Studies in Archaeology 8(1):704--706. \weburl{heritageuniversityofkerala.com/JournalPDF/Volume8.1/38.pdf}
\bibitem[Aneesh(2025)]{aneesh2025} Aneesh S (2025) Regnal years of Kotha Ravi Vijayaraga, a later Chera ruler of Mahodayapuram. Heritage: Journal of Multidisciplinary Studies in Archaeology 10 (2022--23):448--451. \weburl{heritageuniversityofkerala.com/JournalPDF/Volume10/30.pdf}
\bibitem[Bag(2003)]{bag2003} Bag AK (2003) Luni-solar calendar, Kali ahargana and Julian days. Indian Journal of History of Science 38(1):17--37
\bibitem[Cammiade and Gopinatha Rao(1921--1922)]{cammiade1922} Cammiade LA, Gopinatha Rao TA (1921--1922) A second plate of Bhaskara Ravivarman found at Tirunelli. Epigraphia Indica 16:339--345 (No.~27)
\bibitem[Chandran(2022)]{chandran2022} Chandran S (2022) A comprehensive study of medieval and early modern scripts in Kerala. MA thesis in Comparative History (Late Antique, Medieval, and Renaissance Studies), Department of Medieval Studies, Central European University, Vienna, May 2022. Archived copy (Internet Archive, 20 November 2025): \weburl{web.archive.org/web/20251120114931/https://www.etd.ceu.edu/2022/chandran_saranya.pdf}
\bibitem[Cunningham(1883)]{cunningham1883} Cunningham A (1883) Book of Indian Eras, with Tables for Calculating Indian Dates. Thacker, Spink, Calcutta. \weburl{archive.org/details/india.history.resource.89853}
\bibitem[Daniel(1924)]{daniel1924} Daniel KN (1924) Kottayam plate of Vira-Raghava Chakravarti. The Indian Antiquary 53:185--196, 219--229, 244--251
\bibitem[Devadevan(2014)]{devadevan2014} Devadevan MV (2014) Changes in land relations during the decline of the C\={e}ra state. In: Veluthat K, Davis DR Jr (eds) Irreverent History: Essays for M.~G.~S. Narayanan. Primus, Delhi, pp~53--79. ISBN 9789384082147
\bibitem[Devadevan(2020)]{devadevan2020} Devadevan MV (2020) The \textquoteleft Early Medieval\textquoteright{} Origins of India. Cambridge University Press, Cambridge. \doiurl{10.1017/9781108494571}
\bibitem[Dhiraj(2016)]{dhiraj2016} Dhiraj MS (2016) The dynamics of a supra-regional power: Hoysalas in the medieval history of Kerala. Heritage: Journal of Multidisciplinary Studies in Archaeology 4:637--652. \weburl{heritageuniversityofkerala.com/JournalPDF/Volume4/40.pdf}
\bibitem[Elamkulam(2005)]{elamkulam} Elamkulam PN Kunjan Pillai (2005) Elamkulam Kunjanpillayude Thiranjedutha Krithikal, Part~I. Edited by N. Sam. International Centre for Kerala Studies, University of Kerala, Kariavattom, Thiruvananthapuram
\bibitem[Gisl\'{e}n(2018)]{gislen2018} Gisl\'{e}n L (2018) On the epoch of the Kollam era. Journal of Astronomical History and Heritage 21(2\&3):134. \doiurl{10.3724/SP.J.1440-2807.2018.02.03}
\bibitem[Gopinatha Rao(1910--1913)]{tas1} Gopinatha Rao TA (ed) (1910--1913) Travancore Archaeological Series, vol~I. Methodist Publishing House, Madras
\bibitem[Gopinatha Rao(1920)]{tas2} Gopinatha Rao TA (ed) (1920) Travancore Archaeological Series, vol~II. Government Press, Trivandrum
\bibitem[Haridatta(1954)]{haridatta} Haridatta (1954) Grahac\={a}ranibandhana or Parahitaga\d{n}ita. Critically edited with an Introduction and an Appendix by K.~V. Sarma. Kuppuswami Sastri Research Institute, Mylapore, Madras. Reprinted from Journal of Oriental Research, Madras 23 (1953--54)
\bibitem[Innes(1908)]{innes1908} Innes CA (1908) Madras District Gazetteers: Malabar and Anjengo. Edited by F.~B. Evans. Government Press, Madras. \weburl{archive.org/details/dli.ministry.08435}
\bibitem[Joseph(1924)]{joseph1924} Joseph TK (1924) Malabar miscellany. The Indian Antiquary 53:93--97
\bibitem[Joseph(1929)]{joseph1929} Joseph TK (1929) The date of Bh\={a}skara Ravi Varman (a rejoinder). The Indian Antiquary 58:21--27. With a letter of L.~D. Swamikannu Pillai, 11 August 1925
\bibitem[Kielhorn(1896)]{kielhorn1896} Kielhorn F (1896) Dates of the Kollam or Kolamba era. The Indian Antiquary 25:53--56, 174
\bibitem[Kielhorn(1898--1899)]{kielhorn1898} Kielhorn F (1898--1899) Dates of Chola kings. Epigraphia Indica 5:48--49
\bibitem[Kielhorn(1900--1901)]{kielhorn1900} Kielhorn F (1900--1901) The date of the Kottayam (Syrian Christians') plate of Vira-Raghava. Epigraphia Indica 6:83--84. \weburl{archive.org/details/mpl.411.754.epi.6.223}
\bibitem[Kielhorn(1902--1903)]{kielhorn1903} Kielhorn F (1902--1903) A list of inscriptions of Southern India from about A.D. 500. Epigraphia Indica 7, Appendix:1--215
\bibitem[Logan(1887)]{logan1887} Logan W (1887) Malabar Manual, vol~1. Government Press, Madras. Reprint, Asian Educational Services, New Delhi, 2010: \weburl{archive.org/details/malabarmanual0000loga}
\bibitem[Mahalingam(1989)]{mahalingam} Mahalingam TV (1989) A Topographical List of Inscriptions in the Tamil Nadu and Kerala States, vol~V: Kanyakumari, Madras and Madurai Districts. Indian Council of Historical Research and S. Chand, New Delhi
\bibitem[Mathew(2026)]{mathew2026jg} Mathew T (2026) jyotirganita: a Python library for traditional and modern Indian calendrical astronomy, version 1.0.0 {[}software{]}. Zenodo. \doiurl{10.5281/zenodo.23861572}
\bibitem[Mathew and Mathew(2026)]{mathew2026khe} Mathew T, Mathew B (2026) Kerala Historical Ephemeris: daily calendar elements and planetary positions from traditional Indian and modern astronomy, 500--2025 CE, version 1.1.0 {[}data set{]}. Zenodo. \doiurl{10.5281/zenodo.24644053}
\bibitem[Nagam Aiya(1906)]{nagamaiya1906} Nagam Aiya V (1906) The Travancore State Manual, vol~I. Government Press, Trivandrum. \weburl{archive.org/details/india.history.resource.112090}
\bibitem[Narayanan(2013)]{narayanan_perumals} Narayanan MGS (2013) Perumals of Kerala: Brahmin Oligarchy and Ritual Monarchy. Political and Social Conditions of Kerala under the C\={e}ra Perumals of Mak\={o}tai (c.~AD 800--AD 1124). CosmoBooks, Thrissur. First published 1996, from the author\textquoteright{}s 1972 dissertation. Includes the Index to C\={e}ra Inscriptions
\bibitem[Raghava Varier(2021a)]{sii43} Raghava Varier MR (ed) (2021a) South Indian Inscriptions, vol~XLIII: Inscriptions from Kerala. Archaeological Survey of India, New Delhi
\bibitem[Raghava Varier(2021b)]{kas2} Raghava Varier MR (hon. ed) (2021b) Kerala Archaeological Series, No.~2. Department of Archaeology, Government of Kerala, Thiruvananthapuram. February 2021
\bibitem[Rajesh(2022)]{rajesh2022} Rajesh KP (2022) On Mushika lineage and Kola Swarupam: revisiting the epigraphs of Kannur district, Kerala. Heritage: Journal of Multidisciplinary Studies in Archaeology 9 (2021--22):313--319. \weburl{heritageuniversityofkerala.com/JournalPDF/Volume9/17.pdf}
\bibitem[Ramachandran(2023)]{puthusseri2023} Ramachandran P (2023) Kerala Charithrathinte Adisthana Rekhakal. 4th edn, November 2023. Kerala Bhasha Institute (State Institute of Languages), Thiruvananthapuram. Records cited by number
\bibitem[Ramanatha Ayyar(1924--1925)]{tas5} Ramanatha Ayyar AS (ed) (1924--1925) Travancore Archaeological Series, vol~V, parts I--II. Government Press, Trivandrum
\bibitem[Ramanatha Ayyar(1925--1926)]{ramanathaayyar1926} Ramanatha Ayyar AS (1925--1926) Peruneyil record of Kulasekhara-Koyiladhikari. Epigraphia Indica 18:340--345 (No.~40)
\bibitem[Ramanatha Ayyar(1927--1929)]{tas6} Ramanatha Ayyar AS (ed) (1927--1929) Travancore Archaeological Series, vol~VI, parts I--II. Government Press, Trivandrum
\bibitem[Ramanatha Ayyar(1930--1932)]{tas7} Ramanatha Ayyar AS (ed) (1930--1932) Travancore Archaeological Series, vol~VII. Government Press, Trivandrum
\bibitem[Rangacharya(1919a)]{rangacharya1919b} Rangacharya V (1919a) A Topographical List of the Inscriptions of the Madras Presidency, vol~II. Government Press, Madras. \weburl{archive.org/details/in.ernet.dli.2015.532621}
\bibitem[Rangacharya(1919b)]{rangacharya1919c} Rangacharya V (1919b) A Topographical List of the Inscriptions of the Madras Presidency, vol~III. Government Press, Madras. \weburl{archive.org/details/dli.csl.8345}
\bibitem[Rincy et~al.(2023)]{rincy2023} Rincy TP, Sivadas S, Sreeparvathi D, Jacob A (2023) Inscribed in time: a historical analysis of Palayur copper plates. ShodhKosh: Journal of Visual and Performing Arts 4(2):5814--5818. \doiurl{10.29121/shodhkosh.v4.i2.2023.6127}
\bibitem[Sankar(1927)]{sankar1927} Sankar KG (1927) The date of Bhaskara Ravivarman. The Indian Antiquary 56:141--143
\bibitem[Sarkar(1973)]{sarkar1973} Sarkar H (1973) Shrine-interiors of Kerala style of temples. Journal of Kerala Studies 1 (July 1973):1--8
\bibitem[Sarma(1996)]{sarma1996} Sarma KV (1996) Kollam era. Indian Journal of History of Science 31(1):93--99
\bibitem[Sarma(2022)]{sarmasas2022} Sarma SAS (2022) Glory of the Tiruvanantapuram Padman\={a}bhasv\={a}mi temple as described in the M\={a}h\={a}tmyas. In: Ambach M, Buchholz J, H\"{u}sken U (eds) Temples, Texts, and Networks: South Indian Perspectives. Heidelberg Asian Studies Publishing, Heidelberg, pp~95--119. \doiurl{10.11588/hasp.906.c13937}
\bibitem[Schram(1896)]{schram1896} Schram R (1896) On some dates of the Kollam era. The Indian Antiquary 25:9--11
\bibitem[Sewell(1932)]{sewell1932} Sewell R (1932) The Historical Inscriptions of Southern India (Collected till 1923) and Outlines of Political History. Edited by S. Krishnaswami Aiyangar. Madras University Historical Series, No.~V. Madras. \weburl{archive.org/details/in.ernet.dli.2015.206655}
\bibitem[Sewell and Dikshit(1896)]{sewelldikshit1896} Sewell R, Dikshit SB (1896) The Indian Calendar. Swan Sonnenschein, London. \weburl{archive.org/details/indiancalendarwi00seweuoft}
\bibitem[Sreedhara Menon(2010)]{sreedharamenon2010} Sreedhara Menon A (2010) A Survey of Kerala History. E-book (print edition 2007). DC Books, Kottayam
\bibitem[Subrahmanya Aiyar(1921--1923)]{tas3} Subrahmanya Aiyar KV (ed) (1921--1923) Travancore Archaeological Series, vol~III, parts I--II. Government Press, Trivandrum
\bibitem[Subrahmanya Aiyar(1923--1924)]{tas4} Subrahmanya Aiyar KV (ed) (1923--1924) Travancore Archaeological Series, vol~IV. Government Press, Trivandrum
\bibitem[Sundaram Pillai(1895)]{sundarampillai1895} Sundaram Pillai P (1895) Some early sovereigns of Travancore. The Indian Antiquary 24:249--259, 277--285, 305--311, 333--337
\bibitem[Suresh(2024)]{suresh2024} Suresh J (2024) Epigraphic insights into medieval Kerala: unveiling the Kulasekhara era. Heritage: Journal of Multidisciplinary Studies in Archaeology 11(1) (2023--24):902--913. \weburl{heritageuniversityofkerala.com/JournalPDF/Volume11.1/52.pdf}
\bibitem[Swamikannu Pillai(1922)]{swamikannu1922} Swamikannu Pillai LD (1922) An Indian Ephemeris, A.D. 700 to A.D. 1799. 6 vols in 7. Government Press, Madras. Vol~I, part~I (General Principles and Tables): \weburl{archive.org/details/in.ernet.dli.2015.73301}; vol~II (A.D. 800 to A.D. 999): \weburl{archive.org/details/in.ernet.dli.2015.165724}
\bibitem[Varghese(2015)]{varghese2015} Varghese A (2015) Temple managerial groups in early Keralam. Journal of Indian History and Culture 21:69--85
\bibitem[Velu Pillai(1940)]{velupillai1940} Velu Pillai TK (1940) The Travancore State Manual, vol~II. Government of Travancore, Trivandrum. \weburl{archive.org/details/pli.kerala.rare.46799}
\bibitem[Veluthat(1978)]{veluthat} Veluthat K (1978) Brahman Settlements in Kerala: Historical Studies. First edition. Sandhya Publications, Calicut University
\bibitem[Venkayya(1896--1897)]{venkayya1897} Venkayya V (1896--1897) Kottayam plate of Vira-Raghava. Epigraphia Indica 4:290--297 (No.~41)
\end{thebibliography}
\end{document}